\documentclass[11pt,a4paper]{article}

\usepackage[T1]{fontenc}
\usepackage{lmodern}
\usepackage[a4paper,margin=27mm]{geometry}
\usepackage{amsmath,amssymb,amsthm}
\usepackage{microtype}
\usepackage{xcolor}
\usepackage[hidelinks]{hyperref}

\numberwithin{equation}{section}
\newtheorem{theorem}{Theorem}
\newtheorem{corollary}{Corollary}
\newtheorem{lemma}{Lemma}[section]
\theoremstyle{remark}
\newtheorem{remark}{Remark}

\title{An Absolute Continuity Criterion\\
       for PL Circle Maps with Breaks}
\author{%
  {\Large A.\ F.\ Aliev\textsuperscript{1}}%
  \and
  {\Large A.\ A.\ Dzhalilov\textsuperscript{2}}%
}
\date{}
\hypersetup{pdfauthor={A. F. Aliev and A. A. Dzhalilov}}

\begin{document}
\maketitle

{\centering\small
\textsuperscript{1}School of Natural Science, Great Bay University,
Daxue street 16, Songshan Lake,\\
Dongguan, Guangdong 523000, China\\
\href{mailto:aliev95@gbu.edu.cn}{\nolinkurl{aliev95@gbu.edu.cn}}\\[4pt]
\textsuperscript{2}Turin Polytechnic University in Tashkent,
Kichik Halka yuli 17, Tashkent 100095, Uzbekistan\\
\href{mailto:adzhalilov21@gmail.com}{\nolinkurl{adzhalilov21@gmail.com}}\par}

\begin{abstract}
We study the invariant probability measure of a piecewise linear circle homeomorphism with irrational rotation number and finitely many breaks.
For maps with exactly three breaks, the measure is equivalent to Lebesgue measure if and only if the signed Ostrowski expansions of the break coordinates can be chosen so that three explicit series converge.
We extend the criterion to finitely many breaks when the product of the jump ratios over every nonempty proper subset of the breaks differs from one.
For maps admitting expansions that satisfy the first two conditions, a different third series gives a necessary and sufficient condition for equivalence to Lebesgue measure even when some proper subset of breaks has jump product one. In each case covered by these criteria, the invariant measure is singular if the corresponding criterion fails.

The new criterion recovers absolute continuity in Teplinsky's four-break example and gives singularity in another four-break example for which the three original series converge. A further example has an absolutely continuous invariant measure although its break coordinates admit no expansions satisfying the first condition.
\end{abstract}

{\small
\par
}

\section{Introduction}
\label{sec:introduction}

Determining when an invariant probability measure is absolutely continuous with respect to Lebesgue measure is one of the central questions in circle dynamics.
An orientation-preserving circle homeomorphism $T$ with irrational rotation number $\rho$ has a unique invariant probability measure $\mu$ \cite{cfs,katok-hasselblatt}.
When $T$ is topologically conjugate to the rigid rotation $R_\rho$, as in the settings of Denjoy and Yoccoz \cite{denjoy,yoccoz-denjoy}, we write $T=h\circ R_\rho\circ h^{-1}$ and have $\mu=h_\#\ell$, where $\ell$ is normalized Lebesgue measure on the unit circle $S^1=\mathbb R/\mathbb Z$.
The question of absolute continuity of $\mu$ therefore reduces to that of the inverse conjugacy $h^{-1}$.
For smooth circle diffeomorphisms, this question has been studied extensively \cite{herman,yoccoz,arnold,sinai-khanin,ko-diff,khanin-teplinsky-2009,ko-ac,hawkins-schmidt}.

A natural extension of the class of smooth circle diffeomorphisms is provided by piecewise smooth circle homeomorphisms with breaks \cite{herman}.
For the class $P$ homeomorphisms considered here, the derivative exists away from finitely many breaks, is bounded above and away from zero, and its logarithm has bounded variation.
At a break $z$ the positive one-sided derivatives are distinct, and their ratio from left to right, $\sigma(z)=DT(z-0)/DT(z+0)$, is called the jump ratio.
Under suitable piecewise smoothness assumptions, Dzhalilov and Khanin proved singularity of the invariant probability measure for a circle homeomorphism with one break and an irrational rotation number \cite{dk}.
For maps with finitely many breaks, a total jump product different from one forces singularity under the respective regularity assumptions \cite{dlm-singular,dms-several,adouani-conjugation}.
For rotation numbers of bounded type, Adouani and Marzougui showed that a jump product different from one on a single orbit suffices if the derivative is absolutely continuous on each continuity interval \cite{am}.
The role of the jump ratios and the positions of the breaks has also been studied for maps with two breaks \cite{dl-two,dzhalilov-1999,dmla} and in rigidity and singularity results for conjugacies between maps with breaks
\cite{akhadkulov-dzhalilov-mayer,khanin-teplinsky-2013,cunha-smania,adouani-conjugation,dms-conjugation}.

Piecewise linear (PL) circle homeomorphisms are among the simplest examples of class $P$ maps.
Their slopes are constant between consecutive breaks, so the ratios of consecutive slopes cancel around the circle and the total jump product is one.
Consequently, a PL circle homeomorphism cannot have exactly one break.
For a PL circle homeomorphism with two breaks and an irrational rotation number, Herman proved that the two breaks lie on the same orbit if and only if its invariant probability measure is absolutely continuous \cite[VI.(7.7.1)]{herman}.
Related PL families have been studied in connection with affine interval exchanges, piecewise smooth conjugacies, and ratio sets \cite{coelho-lopes-rocha,liousse-2004,liousse-2005,nakada}.
Teplinsky constructed a PL circle homeomorphism with four breaks on pairwise distinct orbits and an absolutely continuous invariant probability measure \cite{teplinsky}.

Teplinsky's example raises the question of how the jump ratios and the positions of the breaks together determine whether the invariant probability measure is absolutely continuous. We give a necessary and sufficient condition for PL circle homeomorphisms with three breaks and any irrational rotation number. We extend the criterion to finitely many breaks when the product of the jump ratios over every nonempty proper subset of the breaks differs from one. When the first two conditions of this finite-break criterion hold, replacing the third condition gives a necessary and sufficient condition for absolute continuity even if some proper subset has jump product one.

The resulting criterion recovers absolute continuity in Teplinsky's example. A second example has an absolutely continuous invariant measure although the first condition fails. In a third example, all three series in the finite-break criterion converge, and the new criterion gives singularity.

Section~\ref{sec:main-results} states the main theorems and their corollaries. Section~\ref{sec:key-lemmas} states the key lemmas and uses them to prove the main results. Section~\ref{sec:three-break-lemma-proofs} proves the lemmas used in the three-break case and the corollaries of Theorem~\ref{thm:three-break}. Section~\ref{sec:finite-break-lemma-proofs} proves the corresponding lemmas for finitely many breaks. Section~\ref{sec:examples} gives three examples in which the product of the jump ratios over a nonempty proper subset of breaks equals one.

\section{Main results}
\label{sec:main-results}

Let $T:S^1\to S^1$ be an orientation-preserving PL homeomorphism with irrational rotation number $\rho\in(0,1)$ and $m$ breaks. By Denjoy's theorem there is an orientation-preserving homeomorphism $h$ such that $T=h\circ R_\rho\circ h^{-1}$, where $R_\rho(x)=x+\rho\pmod 1$. The unique invariant probability measure of $T$ is $\mu:=\mu_T$.

Label the breaks $z_0,\ldots,z_{m-1}$ in positive cyclic order and choose $h$ so that $h(0)=z_0$. For each $i$, set
\[
u_i=h^{-1}(z_i),\qquad
\sigma_i=\sigma(z_i),\qquad
a_i=\log\sigma_i .
\]
Then $u_0=0$. Since the jump ratios multiply to one, $\sum_{i=0}^{m-1}a_i=0$.

Write the continued-fraction expansion of $\rho$ as $\rho=[k_1,k_2,\ldots]$. Let $p_n/q_n$ be its convergents, indexed from $p_0/q_0=0/1$, and put $\delta_n=q_n\rho-p_n$.

For $1\le i<m$, we seek signed Ostrowski expansions \cite{ostrowski}\,\cite[Section~2.1.2]{gp} of the form
\begin{equation}
\label{eq:ostrowski-expansion}
u_i\equiv\sum_{n\ge0} b_{i,n}\delta_n\pmod 1
\end{equation}
with integer digits $b_{i,n}$. Set $b_{0,n}=0$ and $D_n=\sum_{i=0}^{m-1}a_i b_{i,n}$. We use the following two conditions on the digits
\begin{align}
\sum_{n\ge0}\frac{\sum_{i=1}^{m-1}|b_{i,n}|}{k_{n+1}}&<\infty,
\tag{B}\label{cond:digit-summability}\\
\sum_{n\ge0}|D_n|^2&<\infty.
\tag{D}\label{cond:weighted-digit-summability}
\end{align}
Condition \eqref{cond:digit-summability} ensures absolute convergence of the series in \eqref{eq:ostrowski-expansion}.
By Lemma~\ref{lem:digit-tails}, any two expansions of the same point satisfying (B) differ in at most finitely many digits.

There is a geometric interpretation of the digit condition. For $n\ge1$, the continued-fraction identity
\[
|\delta_{n-1}|=k_{n+1}|\delta_n|+|\delta_{n+1}|
\]
and $|\delta_{n+1}|<|\delta_n|$ give
\[
\frac{|b_{i,n}|}{k_{n+1}+1}
\le \frac{|b_{i,n}\delta_n|}{|\delta_{n-1}|}
\le \frac{|b_{i,n}|}{k_{n+1}}.
\]
Thus \eqref{cond:digit-summability} controls the sum of the relative displacements of the break coordinates as the Ostrowski expansions are refined. The quantity in \eqref{cond:weighted-digit-summability} can be written as
\[
D_n=\log\left(\prod_{i=1}^{m-1}\sigma_i^{b_{i,n}}\right),
\]
so that condition requires square summability of the logarithms of these products.

\begin{remark}
\label{rem:digit-recovery}
If $u_i$ admits a signed Ostrowski expansion \eqref{eq:ostrowski-expansion} satisfying \eqref{cond:digit-summability}, its digits at all sufficiently large indices can be recovered from the cyclic order of the orbit of $z_0$ under $T$ and the position of $z_i$ relative to that orbit. At such an index $n$, choose a positive integer $k$ so that the points
\[
z_0,\quad T^kz_0,\quad T^{2k}z_0,\quad T^{(-1)^{n-1}q_{n-1}}z_0,
\quad T^{3k}z_0
\]
occur in this positive cyclic order. Let $M_{i,n}$ be the unique integer $j\in[-q_n/2,q_n/2)$ for which $z_i$ lies in the positively oriented open interval $(T^{j-k}z_0,T^{j+k}z_0)$. The digits are then given by
\[
b_{i,n}=\frac{M_{i,n+1}-M_{i,n}}{q_n}
\qquad\text{for all sufficiently large }n.
\]
We prove the assertion after the proof of Lemma~\ref{lem:digit-tails}.
\end{remark}

\subsection{Three breaks}

Let $m=3$. Since $a_0+a_1+a_2=0$ and all three log jumps are nonzero, we choose the base break $z_0$ so that $a_1$ and $a_2$ have the same sign. Set
\begin{equation}
\label{eq:common-log-jump-sign}
s=\operatorname{sign}(a_1)=\operatorname{sign}(a_2)\in\{-1,1\}.
\end{equation}
For each $n$, let $h_n$ be the larger of the two weighted digit magnitudes.
\begin{equation}
\label{eq:three-break-height}
h_n=\max_{i=1,2}|a_i b_{i,n}|.
\end{equation}
The three-break criterion also requires
\begin{equation*}
\tag{H}
\label{cond:three-break-exponential}
\sum_{\substack{n\ge0\\s(-1)^n=-1}}
\frac{e^{h_n}-1}{k_{n+1}}<\infty.
\end{equation*}
The sum runs over odd indices if $s=1$ and even indices if $s=-1$.

\begin{theorem}
\label{thm:three-break}
The measure $\mu$ is equivalent to $\ell$ if and only if $u_1,u_2$ have signed Ostrowski expansions satisfying \eqref{cond:digit-summability}, \eqref{cond:weighted-digit-summability}, and \eqref{cond:three-break-exponential}.
If there is no pair of expansions satisfying all three conditions, then $\mu\perp\ell$.
\end{theorem}

\begin{corollary}
\label{cor:two-break-orbits}
If the three breaks lie on exactly two orbits of $T$, then $\mu\perp\ell$.
\end{corollary}

\begin{corollary}
\label{cor:bounded-type}
If $\rho$ is of bounded type, then $\mu\sim\ell$ if and only if all three breaks lie on a single orbit of $T$.
\end{corollary}

\begin{corollary}
\label{cor:bounded-height-parity}
Suppose the partial quotients $k_{n+1}$ are bounded over the indices $n$ for which $s(-1)^n=-1$, with $s$ as in \eqref{eq:common-log-jump-sign}. Then $\mu\sim\ell$ if and only if $u_1,u_2$ admit signed Ostrowski expansions satisfying \textup{(B)} and \textup{(D)}.
\end{corollary}

If $a_1/a_2\in\mathbb Q$, the criterion can be checked using the digits of a single point.
Write $a_1/a_2=m_1/m_2$, where $m_1,m_2$ are coprime positive integers, and put
\begin{equation}
\label{eq:rotation-subgroup}
G_\rho=\{j\rho\bmod 1 : j\in\mathbb Z\}\subset S^1.
\end{equation}
Choose integers $r_1,r_2$ with $m_1r_1+m_2r_2=1$ and define
\[
v=r_2u_1-r_1u_2\pmod 1.
\]
Write $d_n$ for the digits of a signed Ostrowski expansion
\[
v\equiv\sum_{n\ge0}d_n\delta_n\pmod 1.
\]

\begin{corollary}
\label{cor:rational-log-jumps}
Suppose $a_1/a_2\in\mathbb Q$. Then $\mu\sim\ell$ if and only if $m_1u_1+m_2u_2\in G_\rho$ and $v$ admits a signed Ostrowski expansion whose digits satisfy
\[
\sum_{n\ge0}\frac{|d_n|}{k_{n+1}}<\infty,\qquad
\sum_{\substack{n\ge0\\s(-1)^n=-1}}
\frac{\exp\!\bigl(m_2|a_1|\,|d_n|\bigr)-1}{k_{n+1}}<\infty.
\]
In particular, if $a_1=a_2$, we may take $r_1=0$ and $r_2=1$, so that $v=u_1$.
The orbit condition becomes $u_1+u_2\in G_\rho$, and both sums are tested on the digits of $u_1$.
\end{corollary}

\subsection{Finitely many breaks}

For the finite-break extension we impose the condition
\begin{equation*}
\tag{S}
\label{cond:jump-subsets}
\prod_{i\in J}\sigma_i\ne 1
\qquad
\text{for every nonempty proper subset }
J\subset\{0,\ldots,m-1\}.
\end{equation*}
Equivalently, no such subset has log jumps summing to zero. With three breaks this condition holds automatically, since each singleton has nonzero sum and the sum over its complement is the opposite number.

To state the exponential condition, write $(x)_+=\max\{x,0\}$ and put
\begin{equation}
\label{eq:finite-break-digit-lengths}
d^+_{i,n}=(b_{i,n}-1)_+,\qquad
d^-_{i,n}=(-b_{i,n})_+,\qquad 1\le i<m.
\end{equation}
For each $n\ge0$, define the piecewise affine functions $V_n^+$ and $V_n^-$ by
\begin{equation}
\label{eq:finite-break-profiles}
V_n^\pm(t)=(-1)^{n+1}\sum_{i=1}^{m-1}a_i(d^\pm_{i,n}-t)_+,
\qquad t\ge0.
\end{equation}
Set
\begin{equation}
\label{eq:finite-break-height}
H_n=\max\left\{0,\ \max_{t\ge0}V_n^+(t),\ \max_{t\ge0}V_n^-(t)\right\}.
\end{equation}
For each sign, the maximum can be found by testing $t=0$ and $t=d^\pm_{i,n}$ for $1\le i<m$.
We define the exponential condition by
\begin{equation*}
\tag{\ensuremath{\bar H}}
\label{cond:finite-break-exponential}
\sum_{n\ge0}\frac{e^{H_n}-1}{k_{n+1}}<\infty.
\end{equation*}

\begin{theorem}
\label{thm:finite-break}
Suppose that \eqref{cond:jump-subsets} holds. Then $\mu\sim\ell$ if and only if the coordinates $u_1,\ldots,u_{m-1}$ have signed Ostrowski expansions satisfying \eqref{cond:digit-summability}, \eqref{cond:weighted-digit-summability}, and \eqref{cond:finite-break-exponential}.
If there are no such expansions, then $\mu\perp\ell$.
\end{theorem}

The following criterion also applies when \eqref{cond:jump-subsets} fails.
For each $n\ge0$, define
\begin{equation}
\label{eq:full-profile-mass}
\mathcal M_n=\sum_{t\in\mathbb Z_{\ge0}}
\left((e^{V_n^+(t)}-1)_++(e^{V_n^-(t)}-1)_+\right).
\end{equation}
The sum is finite because $V_n^+(t)=V_n^-(t)=0$ for $t\ge\sum_{i=1}^{m-1}|b_{i,n}|$. Consider the condition
\begin{equation*}
\tag{M}
\label{cond:full-profile}
\sum_{n\ge0}\frac{\mathcal M_n}{k_{n+1}}<\infty.
\end{equation*}

\begin{theorem}
\label{thm:full-profile}
Let $m\ge2$ and fix signed Ostrowski expansions of $u_1,\ldots,u_{m-1}$ satisfying \eqref{cond:digit-summability} and \eqref{cond:weighted-digit-summability}. Then
\[
\mu\sim\ell\quad\Longleftrightarrow\quad\textup{\eqref{cond:full-profile}}.
\]
If \eqref{cond:full-profile} fails for these expansions, then $\mu\perp\ell$.
\end{theorem}

Under \eqref{cond:digit-summability} and \eqref{cond:jump-subsets}, conditions \eqref{cond:full-profile} and \eqref{cond:finite-break-exponential} are equivalent (see Lemma~\ref{lem:full-profile-height}).
For three breaks, choose the base break as in Theorem~\ref{thm:three-break} and assume \eqref{cond:digit-summability} and \eqref{cond:weighted-digit-summability}. By Lemmas~\ref{lem:three-break-integrability} and~\ref{lem:finite-break-integrability}, conditions \eqref{cond:three-break-exponential} and \eqref{cond:full-profile} are each equivalent to $e^\varphi\in L^1(\ell)$ for the same transfer function $\varphi$. Since \eqref{cond:jump-subsets} holds automatically for three breaks, Lemma~\ref{lem:full-profile-height} then gives the equivalence of \eqref{cond:three-break-exponential} and \eqref{cond:finite-break-exponential}.

Section~\ref{sec:examples} gives three examples in which \eqref{cond:jump-subsets} fails. Teplinsky's example satisfies \eqref{cond:digit-summability}, \eqref{cond:weighted-digit-summability}, and \eqref{cond:full-profile}. The second example has an absolutely continuous invariant measure without \eqref{cond:digit-summability}. The third satisfies \eqref{cond:digit-summability}, \eqref{cond:weighted-digit-summability}, and \eqref{cond:finite-break-exponential}, but fails \eqref{cond:full-profile}.

\section{Key lemmas and proofs of the main results}
\label{sec:key-lemmas}

In the rotation coordinate, put $g(x)=\log DT(h(x))$, using the right-hand derivative at the breaks. We consider the equation
\begin{equation}
\label{eq:log-slope}
\varphi\circ R_\rho-\varphi=g
\qquad \ell\text{-almost everywhere}.
\end{equation}
We call a measurable solution $\varphi$ that is real and finite $\ell$-almost everywhere a transfer function.

The following three lemmas are proved in Section~\ref{sec:three-break-lemma-proofs}.

\begin{lemma}
\label{lem:measure-reduction}
The measure $\mu$ is equivalent to $\ell$ if and only if \eqref{eq:log-slope} has a transfer function $\varphi$ with
\[
\int_{S^1}e^{\varphi(x)}\,d\ell(x)<\infty.
\]
If no transfer function has an integrable exponential, then $\mu\perp\ell$.
\end{lemma}

\begin{lemma}
\label{lem:three-break-transfer}
Suppose that $m=3$. Equation \eqref{eq:log-slope} has a transfer function if and only if $u_1,u_2$ have signed Ostrowski expansions satisfying \eqref{cond:digit-summability} and \eqref{cond:weighted-digit-summability}.
\end{lemma}

\begin{lemma}
\label{lem:three-break-integrability}
Suppose that $m=3$, with the base break chosen as in Theorem~\ref{thm:three-break}. Fix signed Ostrowski expansions of $u_1,u_2$ satisfying \eqref{cond:digit-summability} and \eqref{cond:weighted-digit-summability}. For any transfer function $\varphi$ of \eqref{eq:log-slope}, the integral $\int_{S^1}e^{\varphi(x)}\,d\ell(x)$ is finite if and only if the chosen expansions satisfy \eqref{cond:three-break-exponential}.
\end{lemma}

\begin{proof}[Proof of Theorem~\ref{thm:three-break}]
Suppose that $\mu\sim\ell$. Lemma~\ref{lem:measure-reduction} gives a transfer function with integrable exponential. By Lemma~\ref{lem:three-break-transfer}, we can choose expansions of $u_1,u_2$ satisfying \eqref{cond:digit-summability} and \eqref{cond:weighted-digit-summability}. Lemma~\ref{lem:three-break-integrability} then gives \eqref{cond:three-break-exponential} for those expansions.

Conversely, assume that the expansions satisfy all three conditions. Lemmas~\ref{lem:three-break-transfer} and \ref{lem:three-break-integrability} give a transfer function with integrable exponential, so $\mu\sim\ell$ by Lemma~\ref{lem:measure-reduction}. If the three conditions cannot be met, the necessity argument rules out a transfer function with integrable exponential. Lemma~\ref{lem:measure-reduction} then gives $\mu\perp\ell$.
\end{proof}

The next three lemmas are proved in Section~\ref{sec:finite-break-lemma-proofs}.

\begin{lemma}
\label{lem:finite-break-transfer}
Suppose that \eqref{cond:jump-subsets} holds. Equation \eqref{eq:log-slope} has a transfer function if and only if $u_1,\ldots,u_{m-1}$ have signed Ostrowski expansions satisfying \eqref{cond:digit-summability} and \eqref{cond:weighted-digit-summability}.
\end{lemma}

\begin{lemma}
\label{lem:finite-break-integrability}
Fix signed Ostrowski expansions of $u_1,\ldots,u_{m-1}$ satisfying \eqref{cond:digit-summability} and \eqref{cond:weighted-digit-summability}. Equation \eqref{eq:log-slope} has a transfer function. For every transfer function $\varphi$, the integral $\int_{S^1}e^{\varphi(x)}\,d\ell(x)$ is finite if and only if the chosen expansions satisfy \eqref{cond:full-profile}.
\end{lemma}

\begin{lemma}
\label{lem:full-profile-height}
Suppose that \eqref{cond:jump-subsets} holds and fix signed Ostrowski expansions satisfying \eqref{cond:digit-summability}. Then \eqref{cond:full-profile} and \eqref{cond:finite-break-exponential} are equivalent.
\end{lemma}

\begin{proof}[Proof of Theorem~\ref{thm:finite-break}]
Under \eqref{cond:jump-subsets}, Lemma~\ref{lem:finite-break-transfer} gives a transfer function if and only if there are signed Ostrowski expansions satisfying \eqref{cond:digit-summability} and \eqref{cond:weighted-digit-summability}. For any such expansions, Lemmas~\ref{lem:finite-break-integrability} and~\ref{lem:full-profile-height} show that the exponential of a transfer function is integrable if and only if \eqref{cond:finite-break-exponential} holds. Lemma~\ref{lem:measure-reduction} then gives $\mu\sim\ell$ if there are expansions satisfying all three conditions and $\mu\perp\ell$ otherwise.
\end{proof}

\begin{proof}[Proof of Theorem~\ref{thm:full-profile}]
Lemma~\ref{lem:finite-break-integrability} shows that a transfer function with integrable exponential exists exactly when the fixed expansions satisfy \eqref{cond:full-profile}. Lemma~\ref{lem:measure-reduction} gives $\mu\sim\ell$ in that case and $\mu\perp\ell$ otherwise.
\end{proof}

\section{Proofs of the lemmas for three breaks}
\label{sec:three-break-lemma-proofs}

The proof of Lemma~\ref{lem:measure-reduction} applies to finitely many breaks. In the remaining subsections we take $m=3$ and choose the base break as in Theorem~\ref{thm:three-break}.

\subsection{The invariant measure and the cohomological equation}

The function $g$ is a step function with jumps $a_i=g(u_i-0)-g(u_i+0)$ at $u_i$.
Writing $0=u_0<u_1<\cdots<u_{m-1}<u_m=1$, we have
\begin{equation}
\label{eq:log-slope-step-function}
g(x)=\sum_{i=0}^{m-1}\log DT(z_i+0)\,\mathbf 1_{[u_i,u_{i+1})}(x).
\end{equation}
By the zero-mean property of the log derivative \cite[VI.(1.1)]{herman}, we have
\begin{equation}
\label{eq:log-slope-zero-mean}
\int_{S^1}g\,d\ell=\int_{S^1}\log DT\,d\mu=0.
\end{equation}

\begin{proof}[Proof of Lemma~\ref{lem:measure-reduction}]
An orientation-preserving PL circle homeomorphism with irrational rotation number is bi-Lipschitz and ergodic with respect to $\ell$. Its unique invariant probability $\mu$ is therefore either equivalent or singular with respect to $\ell$ \cite[\S2, Remarque~2]{liousse-2005}.

Suppose that $\mu\sim\ell$ and let $p=d\mu/d\ell$. Invariance and change of variables give $p(y)=p(Ty)DT(y)$ for $\ell$-almost every $y$. Taking logarithms and substituting $y=h(x)$ gives \eqref{eq:log-slope} with $\varphi=-\log(p\circ h)$. Since $A=\{y:0<p(y)<\infty\}$ has full $\ell$-measure,
\[
\int_{S^1} e^{\varphi(x)}\,d\ell(x)
=\int_A \frac{1}{p(y)}\,d\mu(y)
=\ell(A)=1.
\]

Conversely, suppose that $\varphi$ solves \eqref{eq:log-slope} and that $C=\int_{S^1}e^\varphi\,d\ell<\infty$.
It suffices to show that $(h^{-1})_\#\ell$ has density $C^{-1}e^\varphi$ with respect to $\ell$.
Define two probabilities on the rotation circle by
\[
\nu=C^{-1}e^\varphi\ell,\qquad \nu_0=(h^{-1})_\#\ell.
\]
For every Borel set $E$, the transfer equation and invariance of $\ell$ under $R_\rho$ give
\[
\nu(R_\rho E)= C^{-1}\int_E e^{\varphi(R_\rho x)}\,d\ell(x)
=\int_E e^g\,d\nu .
\]
The conjugacy and change of variables under $T$ give the same identity for $\nu_0$.
\[
\nu_0(R_\rho E)=\ell(T(h(E)))=\int_{h(E)}DT\,d\ell
=\int_E e^g\,d\nu_0.
\]
Thus both probabilities are conformal for $g$ over $R_\rho$. Since $g$ has bounded variation and zero mean, the conformal probability is unique \cite[\S1, theorem following Proposition~1.1]{anss}. Hence $\nu_0=\nu\sim\ell$, because the density of $\nu$ is positive and finite $\ell$-almost everywhere. Applying $h_\#$ gives $\ell\sim\mu$. If no transfer function has an integrable exponential, then $\mu\perp\ell$.
\end{proof}

\subsection{Existence of a measurable transfer function}

The convergents satisfy \cite[Theorem~149]{hardy-wright}
\[
p_{n+1}=k_{n+1}p_n+p_{n-1},
\qquad
q_{n+1}=k_{n+1}q_n+q_{n-1}
\qquad(n\ge1).
\]
Put $\Delta_n=|\delta_n|$. Since $\delta_n=(-1)^n\Delta_n$ \cite[Theorem~171]{hardy-wright}, the recurrences give
\begin{equation}
\label{eq:rotation-error-recurrence}
k_{n+1}\Delta_n=\Delta_{n-1}-\Delta_{n+1}
\qquad(n\ge1).
\end{equation}
Also, the recurrence for the denominators and their monotonicity give $q_{n+2}\ge 2q_n$.

The error formula in \cite[Theorem~171]{hardy-wright} gives the bounds
\[
\frac1{q_n+q_{n+1}}<\Delta_n<\frac1{q_{n+1}}.
\]
For $n\ge1$, substituting the recurrence for $q_{n+1}$ gives
\[
\frac1{k_{n+1}+2}\le
\frac{q_n}{q_n+q_{n+1}}<q_n\Delta_n
<\frac{q_n}{q_{n+1}}\le\frac1{k_{n+1}}.
\]
Since $k_{n+1}+2\le3k_{n+1}$, this gives the first pair of bounds below. Applying the error bound at index $n-1$ and using $q_{n-1}\le q_n$ gives the bound for $\Delta_{n-1}$.
\begin{equation}
\label{eq:proof-cf}
\frac1{3k_{n+1}}<q_n\Delta_n<\frac1{k_{n+1}},\qquad
\Delta_{n-1}>\frac1{2q_n}
\quad(n\ge1).
\end{equation}
Writing $\|y\|$ for the distance to the nearest integer, the best-approximation property of the convergents gives \cite[V.(7.4)]{herman}
\begin{equation}
\label{eq:best-approximation}
\|j\rho\|\ge\Delta_{n-1}\qquad
(n\ge1,\ j\in\mathbb Z,\ 0<|j|<q_n).
\end{equation}

For $y\in\mathbb R$, let $\lfloor y\rfloor$ be the greatest integer at most $y$ and let $[y]=\lfloor y+\tfrac12\rfloor$ be a nearest integer to $y$. Thus $\|y\|=|y-[y]|$.

\begin{lemma}
\label{lem:digit-tails}
Let $(d_j)_{j\ge0}$ be a sequence of integers with $\sum_{j\ge0}|d_j|/k_{j+1}<\infty$. Define $u\in S^1$ and the quantities $M_n,r_n$ by
\[
u\equiv\sum_{j\ge0}d_j\delta_j\pmod 1,\qquad
M_n=\sum_{j<n}d_jq_j,\qquad r_n=\sum_{j\ge n}d_j\delta_j .
\]
Then $u\equiv M_n\rho+r_n\pmod 1$ and
\[
\frac{|M_n|}{q_n}\longrightarrow 0,\qquad
\frac{|r_n|}{\Delta_{n-1}}\longrightarrow 0
\qquad(n\to\infty).
\]
Suppose that $(d'_j)_{j\ge0}$ is another sequence  with $\sum_{j\ge0}|d'_j|/k_{j+1}<\infty$ and representing a point $u'\in S^1$. If $u'=R_\rho^M(u)$ for some $M\in\mathbb Z$, then $d'_j=d_j$ for every sufficiently large $j$.
\end{lemma}

\begin{proof}
Put $\alpha_j=|d_j|/k_{j+1}$. Since $\sum_j\alpha_j<\infty$, we have $\alpha_j\to0$. The error bound $\Delta_j<1/q_{j+1}$ and the inequality $q_{j+1}\ge k_{j+1}$ give $|d_j\delta_j|\le\alpha_j$, so the series for $u$ and $r_n$ converge absolutely. Splitting the series for $u$ at $n$ and using $\delta_j=q_j\rho-p_j$, we get
\[
u\equiv\sum_{j<n}d_j(q_j\rho-p_j)+r_n
\equiv M_n\rho+r_n\pmod 1,
\]
because $\sum_{j<n}d_jp_j$ is an integer.

\smallskip
To estimate $r_n$, we sum \eqref{eq:rotation-error-recurrence} over $n\le j\le K$, where $n\ge1$, and obtain
\[
\sum_{j=n}^{K} k_{j+1}\Delta_j
=\sum_{j=n}^{K}(\Delta_{j-1}-\Delta_{j+1})
=\Delta_{n-1}+\Delta_n-\Delta_K-\Delta_{K+1}.
\]
Since $\Delta_K\to0$, the infinite sum on the left is $\Delta_{n-1}+\Delta_n$. Therefore
\[
|r_n|
\le\sum_{j\ge n}|d_j|\Delta_j
=\sum_{j\ge n}\alpha_j k_{j+1}\Delta_j
\le \bigl(\sup_{j\ge n}\alpha_j\bigr)(\Delta_{n-1}+\Delta_n).
\]
Dividing by $\Delta_{n-1}$ and using $\Delta_n<\Delta_{n-1}$, we obtain $|r_n|/\Delta_{n-1}\le2\sup_{j\ge n}\alpha_j$, which tends to zero.

\smallskip
To show that $M_n/q_n\to0$, we split the sum at a fixed index $N$ and use the growth of $q_n$ to control the terms with $j\ge N$.
The recurrence for the denominators gives $k_{j+1}q_j\le q_{j+1}$, so $|d_j|q_j\le\alpha_jq_{j+1}$. We also have
\[
\sum_{j=0}^{n-1}\frac{q_{j+1}}{q_n}
\le \sum_{j=0}^{n-1}2^{-\lfloor(n-j-1)/2\rfloor}
\le \sum_{k=0}^{\infty}2^{-\lfloor k/2\rfloor}=4.
\]
The first inequality follows by applying $q_{i+2}\ge2q_i$ repeatedly and using monotonicity for a remaining single step.

Given $\varepsilon>0$, choose $N$ so that $\alpha_j\le\varepsilon$ for all $j\ge N$. For $n>N$, split the sum at $N$ to obtain
\[
\frac{|M_n|}{q_n}
\le \frac{\sum_{j<N}|d_j|q_j}{q_n}
   +\varepsilon\sum_{j=N}^{n-1}\frac{q_{j+1}}{q_n}
\le \frac{\sum_{j<N}|d_j|q_j}{q_n}+4\varepsilon .
\]
For fixed $N$, the first numerator is constant while $q_n\to\infty$. Thus $\limsup_{n\to\infty}|M_n|/q_n\le4\varepsilon$. Since $\varepsilon$ is arbitrary, $|M_n|/q_n\to0$.

\smallskip
We now use the two limits to compare the digits of points on the same rotation orbit.
First suppose that $u\equiv M\rho\pmod 1$ for some fixed integer $M$. From the congruence for $u$, we get $(M-M_n)\rho\equiv r_n\pmod 1$. The estimates just proved give, for all sufficiently large $n$,
\[
|M-M_n|<q_n,\qquad \|(M-M_n)\rho\|\le |r_n|<\Delta_{n-1}.
\]
If $M-M_n\ne0$, \eqref{eq:best-approximation} would give $\|(M-M_n)\rho\|\ge\Delta_{n-1}$. Thus $M_n=M$ for all sufficiently large $n$. It follows that $d_nq_n=M_{n+1}-M_n=0$ for such $n$, so $d_n=0$.

Now suppose that $u'=R_\rho^M(u)$. The sequence $(d'_j-d_j)_{j\ge0}$ represents $u'-u\equiv M\rho\pmod 1$ and  satisfies $\sum_{j\ge0}|d'_j-d_j|/k_{j+1}<\infty$ by the triangle inequality. Applying the preceding argument to this sequence gives $d'_j=d_j$ for every sufficiently large $j$.
\end{proof}

\begin{proof}[Proof of Remark~\ref{rem:digit-recovery}]
The fourth point in the cyclic order in the remark has rotation coordinate $\Delta_{n-1}$, since $(-1)^{n-1}\delta_{n-1}=\Delta_{n-1}$. For large $n$, density of the rotation orbit lets us choose $k\ge1$ with $\theta=k\rho\bmod 1$ in $(\Delta_{n-1}/3,\Delta_{n-1}/2)$. Conversely, the stated cyclic order ensures $2\theta<\Delta_{n-1}<3\theta<1$. Indeed, the coordinates of $T^kz_0,T^{2k}z_0,T^{3k}z_0$ increase in that order starting at $0$, so no reduction modulo one occurs in the first three multiples of $\theta$.

In rotation coordinates the interval $(T^{j-k}z_0,T^{j+k}z_0)$ is centered at $j\rho$ and has radius $\theta$. The centers have pairwise distance at least $\Delta_{n-1}$ by \eqref{eq:best-approximation}, since distinct indices in $[-q_n/2,q_n/2)$ differ by less than $q_n$. As $2\theta<\Delta_{n-1}$, these intervals are disjoint.

Fix an expansion satisfying \eqref{cond:digit-summability} and set $\widetilde M_{i,n}=\sum_{j<n}b_{i,j}q_j$. Lemma~\ref{lem:digit-tails} gives $\widetilde M_{i,n}=o(q_n)$ and $\|u_i-\widetilde M_{i,n}\rho\|=o(\Delta_{n-1})$. For large $n$, $\widetilde M_{i,n}$ belongs to $[-q_n/2,q_n/2)$ and the latter distance is less than $\Delta_{n-1}/3<\theta$. Thus $z_i$ lies in the interval with index $\widetilde M_{i,n}$, so $M_{i,n}=\widetilde M_{i,n}$. The digit formula follows from $\widetilde M_{i,n+1}-\widetilde M_{i,n}=b_{i,n}q_n$.
\end{proof}

We use the following theorem of Guenais and Parreau \cite[Theorem~2]{gp}.

\begin{theorem}
\label{thm:gp}
Let $f$ be a real step function on $S^1$ with $\int_{S^1}f\,d\ell=0$. Let $\beta_0,\ldots,\beta_{r-1}$ be its distinct discontinuities, where $r\ge2$.
Write $\gamma_i=f(\beta_i-0)-f(\beta_i+0)$ for the jump at $\beta_i$, and fix $\theta\in S^1$.

Suppose there is a partition $\mathcal P$ of $\{0,\ldots,r-1\}$ with the following properties, for any choice of a base point $\beta_J$ among the $\beta_i$ with $i\in J$ in each block $J\in\mathcal P$.
\begin{enumerate}
\renewcommand{\labelenumi}{(\roman{enumi})}
\item For every $J\in\mathcal P$, the sum $\sum_{i\in J}\gamma_i$ is an integer.
\item In each block $J$, there are signed Ostrowski digits $b_{i,n}$ such that
\[
\beta_i-\beta_J\equiv\sum_{n\ge0}b_{i,n}\delta_n\pmod 1,
\qquad
\sum_{n\ge0}\frac{|b_{i,n}|}{k_{n+1}}<\infty
\qquad(i\in J).
\]
With $D_{J,n}=\sum_{i\in J}\gamma_i b_{i,n}$, we have $\sum_{n\ge0}\|D_{J,n}\|^2<\infty$ for each $J$.
\item For these digits there is an integer $K$ such that
\begin{equation}
\label{eq:gp-phase}
\theta\equiv K\rho-\sum_{J\in\mathcal P}\left(
\beta_J\sum_{i\in J}\gamma_i+
\sum_{n\ge0}[D_{J,n}]\delta_n\right)
\pmod 1.
\end{equation}
\end{enumerate}
Then there exists a measurable function $U$ of modulus one such that
\begin{equation}
\label{eq:gp-multiplicative}
e^{2\pi i f}=e^{2\pi i\theta}\frac{U}{U\circ R_\rho}
\qquad\ell\text{-almost everywhere}.
\end{equation}
If $\sum_{i\in J}\gamma_i\notin\mathbb Z$ for every nonempty proper subset $J$ of $\{0,\ldots,r-1\}$, conditions (i)--(iii) are also necessary for \eqref{eq:gp-multiplicative} to have a solution, and the partition consists of a single block.
\end{theorem}

We now use Theorem~\ref{thm:gp} to prove Lemma~\ref{lem:three-break-transfer}.

\begin{proof}[Proof of Lemma~\ref{lem:three-break-transfer}]
\textbf{Necessity.}
Suppose that $\varphi$ solves \eqref{eq:log-slope}. Exponentiating after multiplication by $2\pi it$ gives
\begin{equation}
\label{eq:three-break-multiplicative}
e^{2\pi itg}=\frac{U_t}{U_t\circ R_\rho},
\qquad U_t=e^{-2\pi it\varphi}.
\end{equation}
We apply Theorem~\ref{thm:gp} to $f=tg$ with phase $\theta=0$. By \eqref{eq:log-slope-zero-mean}, $f$ has zero mean, and its jumps at $u_0,u_1,u_2$ are $t a_0,t a_1,t a_2$. Since $a_0+a_1+a_2=0$, a sum over a nonempty proper subset has the form $\pm t a_i$ for some $i$.
Let $\mathcal E=\bigcup_{i=0}^2 a_i^{-1}\mathbb Z$. This is the countable set of parameters $t$ for which at least one nonempty proper subset of the jumps of $tg$ has integer sum. The necessity hypothesis of Theorem~\ref{thm:gp} holds for every $t\notin\mathcal E$.

For every such $t$, only the block $\{0,1,2\}$ is possible. Take its base point to be $u_0=0$. Condition (ii) gives expansions of $u_1,u_2$ satisfying \eqref{cond:digit-summability}. The digits supplied for $u_0=0$ are eventually zero by Lemma~\ref{lem:digit-tails}, so we can replace them by $b_{0,n}=0$ when testing convergence. The square sum in (ii) then gives
\begin{equation}
\label{eq:three-break-modular-square}
\sum_{n\ge0}\|tD_n\|^2<\infty,\qquad
D_n=a_1b_{1,n}+a_2b_{2,n}.
\end{equation}
We now derive \eqref{cond:weighted-digit-summability} from \eqref{eq:three-break-modular-square}. We first fix a single sequence $(D_n)$ and show that it satisfies \eqref{eq:three-break-modular-square} for every $t\notin\mathcal E$. We then show that $|tD_n|<1/2$ for all sufficiently large $n$, uniformly for $0\le t\le1$. For any fixed $t\in(0,1)\setminus\mathcal E$, this gives $\|tD_n\|=t|D_n|$ for all sufficiently large $n$. Hence \eqref{eq:three-break-modular-square} implies $\sum_{n\ge0}|D_n|^2<\infty$, which is \eqref{cond:weighted-digit-summability}.

\smallskip
To use \eqref{eq:three-break-modular-square} for different values of $t$, we need to keep the expansions of $u_1,u_2$ fixed.
Choose $t_*\in(0,1)\setminus\mathcal E$ and fix the expansions of $u_1,u_2$ obtained for $t_*$. From now on, $D_n$ is computed from this fixed pair. For any other $t\notin\mathcal E$, Theorem~\ref{thm:gp} may give a different pair of expansions. Both pairs satisfy \eqref{cond:digit-summability} and represent the same two points. By Lemma~\ref{lem:digit-tails}, the digits in the two pairs agree from some index onward, which may depend on $t$. The series in \eqref{eq:three-break-modular-square} for this $t$ therefore changes in only finitely many terms when we use the fixed pair. It follows that \eqref{eq:three-break-modular-square} holds for every $t\notin\mathcal E$ with this same sequence $(D_n)$.

\smallskip
With the digits fixed, we average $\|tD_n\|^2$ over $t\in[0,1]$ to estimate $|D_n|$.
Since $\mathcal E$ is countable, \eqref{eq:three-break-modular-square} gives $\|tD_n\|^2\to0$ for almost every $t\in[0,1]$. The integrands are bounded by $1/4$, so dominated convergence gives
\[
\int_0^1\|tD_n\|^2\,dt\longrightarrow0.
\]
To turn this averaged estimate into a bound on $D_n$, consider a real number $d$. If $|d|\le1$, then $|td|\le1/2$ for $0\le t\le1/2$. Consequently,
\[
\int_0^1\|td\|^2\,dt\ge\int_0^{1/2}t^2d^2\,dt=\frac{d^2}{24}.
\]
If $|d|\ge1$, put $v=t|d|$. The function $\|v\|^2$ has period one and integral $1/12$ over a full period. Since $[0,|d|]$ contains $\lfloor|d|\rfloor$ full periods, we have
\[
\int_0^1\|td\|^2\,dt
=\frac1{|d|}\int_0^{|d|}\|v\|^2\,dv
\ge\frac{\lfloor|d|\rfloor}{12|d|}
\ge\frac1{24}.
\]
The last inequality uses $\lfloor|d|\rfloor\ge |d|/2$ for $|d|\ge1$. Applying the two bounds to $d=D_n$, the second shows that $|D_n|\ge1$ for only finitely many $n$. For all later indices the first gives
\[
|D_n|^2\le24\int_0^1\|tD_n\|^2\,dt\longrightarrow0.
\]
Since $|tD_n|\le |D_n|$ on $[0,1]$, we therefore have $|tD_n|<1/2$ for all $t\in[0,1]$ once $n$ is sufficiently large.

\smallskip
\noindent\textbf{Sufficiency.}
Suppose the chosen expansions satisfy \eqref{cond:digit-summability} and \eqref{cond:weighted-digit-summability}. Fix $t\ne0$. For $f=tg$, take the single block $\{0,1,2\}$ based at $u_0=0$, with $b_{0,n}=0$. Its jump sum is zero, as required in (i). The digit condition in (ii) is \eqref{cond:digit-summability}, and its square sum converges since
\[
\sum_{n\ge0}\|tD_n\|^2\le t^2\sum_{n\ge0}|D_n|^2.
\]
For any other base point $u_j$, subtracting $b_{j,n}$ from each digit gives the required expansions. The jump sum is zero, so the weighted digit sum $tD_n$ is the same for all bases.

Since $D_n\to0$, the integers $[tD_n]$ vanish for large $n$. In \eqref{eq:gp-phase} we may therefore choose
\[
K=\sum_{n\ge0}[tD_n]q_n\in\mathbb Z.
\]
The sum is finite and $\delta_n\equiv q_n\rho\pmod1$, so this choice gives $\theta=0$. The theorem produces a measurable unit-modulus $U_t$ satisfying the first identity in \eqref{eq:three-break-multiplicative}. For $t=0$ take $U_0=1$.

To obtain a real solution of \eqref{eq:log-slope}, we construct a real cocycle $(C_N)_{N\in\mathbb Z}$ and use the functions $U_t$ to verify the hypothesis of the Moore--Schmidt theorem \cite{ms}.

For $N\ge1$, let $C_N(x)=\sum_{j=0}^{N-1}g(R_\rho^j x)$. Set $C_0=0$ and $C_{-N}(x)=-C_N(R_\rho^{-N}x)$. Splitting an orbit sum into two successive parts gives
\[
C_{N+M}(x)=C_N(x)+C_M(R_\rho^N x)
\qquad(N,M\in\mathbb Z).
\]
Thus $(C_N)_{N\in\mathbb Z}$ is the real cocycle generated by $g$ over $R_\rho$.

For fixed $t$, multiply the identities in \eqref{eq:three-break-multiplicative} at $x,R_\rho x,\ldots,R_\rho^{N-1}x$. The intermediate factors cancel, leaving
\[
e^{2\pi itC_N(x)}
=\prod_{j=0}^{N-1}\frac{U_t(R_\rho^j x)}{U_t(R_\rho^{j+1}x)}
=\frac{U_t(x)}{U_t(R_\rho^N x)}
\qquad(N\ge1)
\]
for $\ell$-almost every $x$. The same identity holds at $N=0$ and extends to negative $N$ by the definition of $C_{-N}$.

The identity holds for every $t\in\mathbb R$, so each continuous character $z\mapsto e^{2\pi itz}$ sends the real cocycle to a measurable coboundary. This is the hypothesis of the Moore--Schmidt theorem, which yields a real measurable function $\varphi$, finite almost everywhere, such that
\[
C_N(x)=\varphi(R_\rho^N x)-\varphi(x)
\qquad(N\in\mathbb Z)
\]
for $\ell$-almost every $x$. Taking $N=1$ gives $C_1=g$, hence \eqref{eq:log-slope}.
\end{proof}

\subsection{Integrability of the exponential}
\label{sec:three-break-exponential-proof}

Fix the expansions satisfying \eqref{cond:digit-summability} and \eqref{cond:weighted-digit-summability} in Lemma~\ref{lem:three-break-integrability}. Any two transfer functions differ by a constant almost everywhere, since their difference is invariant under the irrational rotation. To test integrability of the exponential, we can therefore construct a transfer function whose values we can estimate. We first replace each break coordinate by the sum of its first $n$ Ostrowski terms. This gives an approximating equation. We solve these equations in succession so that we can track the change in the exponential integral when a new digit is added.

To describe the approximating equations, write $w(x)=x\bmod 1$ with values in $[0,1)$, $\mathsf S_y f(x)=f(x-y)$ and $\mathcal L f=f\circ R_\rho-f$. Then
\[
g=\sum_{i=1}^2a_i(\mathsf S_{u_i}-I)w,
\]
where $I$ denotes the identity operator.
For $u_i\in[0,1)$, we have
\[
((\mathsf S_{u_i}-I)w)(x)=-u_i+\mathbf1_{[0,u_i)}(x).
\]
Each $(\mathsf S_{u_i}-I)w$ has mean zero and has jumps $1$ at $u_i$ and $-1$ at $0$. Thus the right-hand side has the same jumps and mean as $g$. If $M_{i,n}=\sum_{j<n}b_{i,j}q_j$, then the first $n$ terms of \eqref{eq:ostrowski-expansion} give the coordinate $M_{i,n}\rho$ modulo one. Replacing $u_i$ by this coordinate gives
\[
g^{(n)}=\sum_{i=1}^2a_i(\mathsf S_{M_{i,n}\rho}-I)w.
\]
In particular, $g^{(0)}=0$. As $n\to\infty$, each truncated coordinate tends to $u_i$ by \eqref{cond:digit-summability}. Continuity of translations in $L^1(\ell)$ then gives $g^{(n)}\to g$ in $L^1(\ell)$.

To solve the equation for the change from $g^{(n)}$ to $g^{(n+1)}$, we use signed sums along the rotation. For $K\in\mathbb Z$, write $\sum_j^{[K]}$ for the sum over $0\le j<K$ if $K>0$, the negative of the sum over $K\le j<0$ if $K<0$, and zero if $K=0$. Define
\[
\mathsf C_K f=\sum_j^{[K]}\mathsf S_{(j+1)\rho} f,\qquad
W_n=\mathsf C_{q_n}w.
\]
Let $J_n$ be the projection to $S^1$ of the half-open interval between $0$ and $\delta_n$. It has length $\Delta_n$.

\begin{lemma}
\label{lem:three-break-corrections}
For each $n\ge0$, we have
\[
\mathcal L(\mathcal R_n+\mathcal P_n)=g^{(n+1)}-g^{(n)},
\]
where
\begin{equation}
\label{eq:three-break-corrections}
\begin{aligned}
\mathcal R_n&=-D_n\left(W_n-\int_{S^1}W_n\,d\ell\right),\\
\mathcal P_n&=(-1)^{n+1}
  \sum_{i=1}^2a_i\sum_j^{[b_{i,n}]} \mathsf C_{M_{i,n}+jq_n}\mathbf1_{J_n}.
\end{aligned}
\end{equation}
We call $\mathcal R_n$ the piecewise affine correction and $\mathcal P_n$ the step correction.
Consequently, the sum $\sum_{j<n}(\mathcal R_j+\mathcal P_j)$ solves $\mathcal L\varphi=g^{(n)}$.
\end{lemma}

\begin{proof}
Adding the digit $b_{i,n}$ moves the $i$th approximating break coordinate by $b_{i,n}\delta_n$ modulo one. Hence
\[
g^{(n+1)}-g^{(n)}
=\sum_{i=1}^2 a_i\mathsf S_{M_{i,n}\rho}
  (\mathsf S_{b_{i,n}\delta_n}-I)w.
\]
We first solve for this change as a signed sum of translates of $W_n$. Indeed, $\mathcal L$ commutes with translations, and each term of $\mathcal L \mathsf C_N f$ is a difference of consecutive translates. Thus
\begin{equation}
\label{eq:signed-orbit-sum-identity}
\mathcal L \mathsf C_N f
=\sum_j^{[N]}(\mathsf S_{j\rho}f-\mathsf S_{(j+1)\rho}f)
=(I-\mathsf S_{N\rho})f.
\end{equation}
Taking $N=q_n$ gives $\mathcal LW_n=(I-\mathsf S_{\delta_n})w$. To account for a shift by a signed digit $d$, the same telescoping identity gives
\[
\mathcal L\left(\sum_j^{[d]}\mathsf S_{j\delta_n}W_n\right)
=\sum_j^{[d]}(\mathsf S_{j\delta_n}-\mathsf S_{(j+1)\delta_n})w
=(I-\mathsf S_{d\delta_n})w .
\]
Applying this with $d=b_{i,n}$ and translating by $M_{i,n}\rho$ shows that
\[
Y_n=-\sum_{i=1}^2a_i\sum_j^{[b_{i,n}]}
\mathsf S_{(M_{i,n}+jq_n)\rho}W_n
\]
satisfies $\mathcal L Y_n=g^{(n+1)}-g^{(n)}$.

To prepare for the integral estimates, we rewrite $Y_n$ as a multiple of the unshifted $W_n$ plus a step function, up to a constant. Since $\mathcal L$ commutes with $\mathsf C_N$, \eqref{eq:signed-orbit-sum-identity} gives $\mathsf S_{N\rho}W_n=W_n-\mathsf C_N\mathcal L W_n$. Substituting gives
\[
Y_n=-D_n W_n+
\sum_{i=1}^2a_i\sum_j^{[b_{i,n}]}\mathsf C_{M_{i,n}+jq_n}\mathcal L W_n .
\]
To identify $\mathcal P_n$, note that $\mathcal L W_n(x)=w(x)-w(x-\delta_n)$ equals $\delta_n$ outside $J_n$. On $J_n$ the reduction modulo one changes this difference by $-1$ if $\delta_n>0$ and by $+1$ if $\delta_n<0$. Thus
\[
\mathcal L W_n=\delta_n-(-1)^n\mathbf1_{J_n}.
\]
The constant $\delta_n$ contributes only a constant to $Y_n$, since $\mathsf C_N$ takes a constant $c$ to $Nc$. We may also subtract the mean from $W_n$ in the first term of $Y_n$. These changes give exactly \eqref{eq:three-break-corrections} and leave $\mathcal L Y_n$ unchanged, since $\mathcal L$ annihilates constants.

Finally, summing the identities for the corrections cancels the intermediate $g^{(j)}$. Since $g^{(0)}=0$,
\[
\mathcal L\left(\sum_{j<n}(\mathcal R_j+\mathcal P_j)\right)
=\sum_{j<n}(g^{(j+1)}-g^{(j)})=g^{(n)}.
\]
\end{proof}

To estimate how $\mathcal P_n$ changes the exponential integral, we need to know where it is supported and how large it is there. Formula \eqref{eq:three-break-corrections} expresses $\mathcal P_n$ in terms of indicators of translates of $J_n$, each of length $\Delta_n$. Orbit indices that differ by $q_n$ give translates whose endpoints differ by $\delta_n$ modulo one. We can therefore group the intervals around the $q_n$ points $k\rho$, $1\le k\le q_n$, and estimate the integral on each group.

Put $B_n=|b_{1,n}|+|b_{2,n}|$ and $R_n=4B_n\Delta_n$. For $B_n>0$, let $Q_{n,k}$ be the interval of radius $R_n$ centered at $k\rho$ and set $E_n=\bigcup_{k=1}^{q_n}Q_{n,k}$. If $B_n=0$, put $E_n=\varnothing$. The next lemma bounds the integral of $(e^{\mathcal P_n}-1)_+$ on each $Q_{n,k}$ in terms of $\Delta_n$ and $h_n$. The estimates hold from a sufficiently large level, which may depend on $\rho$ and the fixed expansions.

\begin{lemma}
\label{lem:three-break-profile}
There are positive constants $C_1,C_2,c_1,H_*$ depending only on $a_1,a_2$ such that the following assertions hold.
\begin{enumerate}
\renewcommand{\labelenumi}{(\roman{enumi})}
\item The series $\sum_n q_nR_n$ converges. For all sufficiently large $n$, the intervals $Q_{n,k}$ are pairwise disjoint whenever $B_n>0$, and $\mathcal P_n=0$ outside $E_n$.
\item For all sufficiently large $n$ with $s(-1)^n=1$, we have $(\mathcal P_n)_+\le C_1$.
\item For all sufficiently large $n$ with $s(-1)^n=-1$ and $B_n>0$, we have
\begin{equation}
\label{eq:three-break-profile-mass}
\int_{Q_{n,k}}(e^{\mathcal P_n}-1)_+\,d\ell
\le C_2\Delta_n(e^{h_n}-1)
\qquad(1\le k\le q_n).
\end{equation}
If in addition $h_n\ge H_*$, the same integral is at least $c_1\Delta_n(e^{h_n}-1)$.
\end{enumerate}
\end{lemma}

\begin{proof}
For (i), we first locate the translates of $J_n$ that occur in \eqref{eq:three-break-corrections}. When $B_n=0$, both signed sums in $\mathcal P_n$ vanish, so assume $B_n>0$. For large $n$, Lemma~\ref{lem:digit-tails} gives $|M_{i,n}|<q_n$. Each term in $\mathsf C_{M_{i,n}+jq_n}\mathbf1_{J_n}$ is the indicator of a translate $r\rho+J_n$, with a sign, and $|r|\le |M_{i,n}+jq_n|$.
For the digit $b_{i,n}>0$, the index $j$ runs over $0\le j<b_{i,n}$. For $b_{i,n}<0$, it runs over $b_{i,n}\le j<0$. In both cases $|j|\le |b_{i,n}|\le B_n$, so $|r|\le(1+B_n)q_n$.
Write $r=k+tq_n$, with $1\le k\le q_n$ and $t\in\mathbb Z$. Then
\[
r\rho+J_n=k\rho+t\delta_n+J_n\pmod 1,
\qquad |t|\le B_n+2.
\]
For any $x\in k\rho+t\delta_n+J_n$, the distance on $S^1$ from $x$ to $k\rho$ satisfies
\[
\|x-k\rho\|\le (|t|+1)\Delta_n\le R_n.
\]
In particular, the whole translate lies in $Q_{n,k}$.

By \eqref{cond:digit-summability} and \eqref{eq:proof-cf},
\[
\sum_n q_nR_n=4\sum_n B_nq_n\Delta_n<\infty.
\]
Thus $R_n=o(1/q_n)$. The centers $k\rho$ are at least $\Delta_{n-1}>1/(2q_n)$ apart by \eqref{eq:best-approximation} and \eqref{eq:proof-cf}, so the $Q_{n,k}$ are disjoint for large $n$.
Each indicator in \eqref{eq:three-break-corrections} vanishes outside its translate of $J_n$, and that translate is contained in one of the $Q_{n,k}$. Hence every term is zero outside $E_n$ and so is $\mathcal P_n$.

Since $R_n=4B_n\Delta_n$ and $2R_n<1$ for large $n$, consecutive translates of $J_n$ partition $Q_{n,k}$ up to endpoints.
\[
Q_{n,k}=\bigcup_{t=-4B_n}^{4B_n-1}\bigl(k\rho+t\delta_n+J_n\bigr).
\]

For (ii) and (iii), we compute the value of $\mathcal P_n$ on these intervals by first setting $M_{1,n}=M_{2,n}=0$ in \eqref{eq:three-break-corrections}. Denote the resulting function by $\mathcal P_n^{(0)}$. For a digit $d>0$, the term $\mathsf C_{jq_n}\mathbf1_{J_n}$ in the sum over $0\le j<d$ contributes once to $k\rho+t\delta_n+J_n$ precisely when $0\le t<j$. Thus the coefficient is $(d-1-t)_+$ for $t\ge0$ and zero for $t<0$. Equivalently, on $Q_{n,k}$ we have
\begin{equation}
\label{eq:profile-positive-digit}
\sum_{j=0}^{d-1}\bigl(\mathsf C_{jq_n}\mathbf1_{J_n}\bigr)(x)
=\sum_{t\ge0}(d-1-t)_+\,\mathbf1_{k\rho+t\delta_n+J_n}(x).
\end{equation}
For $d=-e<0$, the terms are $-\mathsf C_{-jq_n}\mathbf1_{J_n}$ with $1\le j\le e$. Each contributes once for $-j\le t\le-1$, so the coefficient is $(e+t+1)_+$ for $t\le-1$ and zero for $t\ge0$.

To see how restoring $M_{i,n}$ affects the coefficient of a fixed interval $r\rho+J_n$, consider the signed sum for the digit $d=b_{i,n}$,
\begin{equation}
\label{eq:profile-digit-signed-sum}
\sum_j^{[d]} \mathsf C_{M_{i,n}+jq_n}\mathbf1_{J_n}.
\end{equation}
The coefficient of the translate with orbit index $r$ in $\mathsf C_L\mathbf1_{J_n}$ is $\mathbf1_{\{r\le L\}}-\mathbf1_{\{r\le0\}}$. Thus replacing $jq_n$ by $jq_n+M_{i,n}$ changes the coefficient only if $r$ lies between these two endpoints. For fixed $i,n$, the intervals between the old and new endpoints are translates of one another by multiples of $q_n$ and have length $|M_{i,n}|<q_n$. They are pairwise disjoint, so at most one $j$-term in \eqref{eq:profile-digit-signed-sum} changes the coefficient of $r\rho+J_n$, and that change has absolute value at most one. After multiplying by $a_i$ and summing over $i=1,2$, we obtain $|\mathcal P_n-\mathcal P_n^{(0)}|\le C_1$ on each interval, with $C_1=|a_1|+|a_2|$.

By \eqref{cond:weighted-digit-summability}, $D_n=a_1b_{1,n}+a_2b_{2,n}$ tends to zero. At a level with $B_n>0$, at least one of $b_{1,n}$ and $b_{2,n}$ is nonzero. If one digit is zero or the two digits have the same sign, the common sign of $a_1,a_2$ gives
\[
|D_n|=|a_1|\,|b_{1,n}|+|a_2|\,|b_{2,n}|
\ge \min(|a_1|,|a_2|).
\]
Thus, for all sufficiently large $n$ with $B_n>0$, both digits are nonzero and $b_{1,n}b_{2,n}<0$.

With both prefix indices set to zero, the positive digit contributes on the intervals with $t\ge0$, and the negative digit contributes on those with $t\le-1$. The two contributions therefore lie on opposite sides of the center. In each contribution the interval coefficient computed above is nonnegative and is multiplied by $(-1)^{n+1}a_i=-s(-1)^n|a_i|$. If $s(-1)^n=1$, this gives $\mathcal P_n^{(0)}\le0$. The estimate $|\mathcal P_n-\mathcal P_n^{(0)}|\le C_1$ gives $(\mathcal P_n)_+\le C_1$, proving (ii).

If $s(-1)^n=-1$, the multiplier is $|a_i|$. The positive heights decrease by $|a_i|$ from one interval to the next away from the center. For a positive digit $d$, the largest coefficient is $d-1$, at $t=0$. For a negative digit $-e$, the largest coefficient is $e$, at $t=-1$. Thus the largest height of $\mathcal P_n^{(0)}$ on each $Q_{n,k}$ is between $h_n-\max_i|a_i|$ and $h_n$, where $h_n=\max_i|a_i b_{i,n}|$.

For the upper bound in (iii), sum over the intervals of length $\Delta_n$ in $Q_{n,k}$ on the parity $s(-1)^n=-1$. On the side corresponding to $a_i$, the positive heights of $\mathcal P_n^{(0)}$ decrease by $|a_i|$ at each step away from the center. If the largest height on that side is $H\le h_n$, the successive positive heights are of the form $H-j|a_i|$, starting at $j=0$. Extending the sum gives
\[
\sum_{\substack{j\ge0\\H-j|a_i|>0}}e^{H-j|a_i|}
\le e^{h_n}\sum_{j\ge0}e^{-j|a_i|}
=\frac{e^{h_n}}{1-e^{-|a_i|}}.
\]
If a side has no positive heights, its sum is zero. On these intervals $\mathcal P_n\le \mathcal P_n^{(0)}+C_1$, so $(e^{\mathcal P_n}-1)_+\le e^{C_1}e^{\mathcal P_n^{(0)}}$.

On an interval where $\mathcal P_n^{(0)}=0$, the contribution can be positive only if the interval occurs in the sum defining $\mathcal P_n$. By the orbit index bound in (i), every such interval has the form $k\rho+t\delta_n+J_n$ with $-B_n-2\le t\le B_n+2$. For fixed $k$, there are $2B_n+5$ integers in this range, so at most $2B_n+5\le7B_n$ intervals can contribute. Each contributes at most $e^{C_1}-1$ to the sum, because $\mathcal P_n^{(0)}=0$ there and $\mathcal P_n\le C_1$. Each interval has length $\Delta_n$, so
\[
\int_{Q_{n,k}}(e^{\mathcal P_n}-1)_+\,d\ell
\le \Delta_n\left(
e^{h_n+C_1}\sum_{i=1}^2\frac{1}{1-e^{-|a_i|}}
+7B_n(e^{C_1}-1)\right).
\]
At levels with $B_n>0$, we have $h_n\ge\min_i|a_i|$ and $B_n\le h_n\sum_{i=1}^2|a_i|^{-1}$. Thus the expression in parentheses is bounded by $C_2(e^{h_n}-1)$ for a constant $C_2$ depending only on $a_1,a_2$. This proves \eqref{eq:three-break-profile-mass}.

For the lower bound, take an interval on which $\mathcal P_n^{(0)}$ attains its largest value. Its length is $\Delta_n$, and the actual value there is at least $h_n-C_3$, where $C_3=\max_i|a_i|+C_1$. Take $H_*=C_3+\log 2$ and $c_1=\tfrac12e^{-C_3}$. If $h_n\ge H_*$, then $e^{h_n-C_3}-1\ge c_1(e^{h_n}-1)$.
On the chosen interval the integrand is therefore at least $c_1(e^{h_n}-1)$. Since the interval has length $\Delta_n$ and the integrand is nonnegative on the rest of $Q_{n,k}$, the integral over $Q_{n,k}$ is at least $c_1\Delta_n(e^{h_n}-1)$.
\end{proof}

To estimate the change in the exponential integral at level $n$, we need to take into account the weight left by the earlier corrections. If $S$ is their sum, adding $\mathcal R_n$ changes the integrand by $e^S(e^{\mathcal R_n}-1)$, while $\mathcal P_n$ can affect it only on $E_n$. We therefore estimate the mass of $E_n$ and the integral of $e^{\mathcal R_n}-1$ against the earlier weight.

This weight is the exponential of an affine function on each atom of the following partition $\mathcal A_n$. Mark $0$ and, for each $j<n$ with $B_j>0$, the jumps of $W_j$ and the endpoints of the intervals in $\mathcal P_j$. The atoms are the intervals between consecutive marked points, with $[0,1)$ as the sole atom if only $0$ is marked. On each atom, $\mathcal P_j$ is constant and $W_j$ has slope $q_j$. Formula \eqref{eq:three-break-corrections} therefore bounds the absolute slope of the earlier sum by
\begin{equation}
\label{eq:previous-corrections-slope}
K_n=\sum_{j<n}|D_j|q_j.
\end{equation}

We allow slopes of absolute value at most $2K_n$ for the application in Lemma~\ref{lem:three-break-partial-integrals}.

\begin{lemma}
\label{lem:three-break-weighted}
The following assertions hold.
\begin{enumerate}
\renewcommand{\labelenumi}{(\roman{enumi})}
\item For large $n$, every atom $I$ of $\mathcal A_n$ satisfies $|I|\ge\Delta_{n-1}$. Also $K_n/q_n\to0$.
\item There is an absolute constant $C_4>0$ such that $\|\mathcal R_n\|_\infty\le C_4|D_n|$.
\item Let $I$ be an atom of $\mathcal A_n$ and use a real coordinate $x$ along $I$. Let $f(x)=e^{\tau x+\gamma}$ on $I$, with $|\tau|\le 2K_n$.
There are an absolute constant $C_5>0$ and a nonnegative sequence $(\eta_n)$ with $\sum_n\eta_n<\infty$ such that, for large $n$ and $t=\pm1$,
\begin{equation}
\label{eq:three-break-weighted}
\int_{I\cap E_n}f\,d\ell\le C_5q_nR_n\int_I f\,d\ell,\qquad
\left|\int_I f(e^{t\mathcal R_n}-1)\,d\ell\right|
\le\eta_n\int_I f\,d\ell .
\end{equation}
The bounds are uniform in $I,\tau,\gamma,t$. The formula for $\eta_n$ in the proof uses a constant depending only on $\sup_j|D_j|$.
\end{enumerate}
\end{lemma}

\begin{proof}
For (i), we use the orbit indices of the marked points to bound the length of an atom. A jump of $W_j$ has the form $k\rho$ with $1\le k\le q_j$. Every endpoint in $\mathcal P_j$ has the form $r\rho$ or $(r+q_j)\rho$, where $r$ indexes a translate of $J_j$ in \eqref{eq:three-break-corrections}. The index bound in the proof of Lemma~\ref{lem:three-break-profile} gives $|r|\le (1+B_j)q_j$ for large $j$. Hence the absolute value of each marked index from level $j$ is at most $(B_j+2)q_j$. For $B_j>0$ we have
\[
\frac{(B_j+2)q_j}{q_{j+1}}
\le \frac{3B_j}{k_{j+1}}\longrightarrow0
\]
by \eqref{cond:digit-summability}. Since $q_{j+1}\le q_n$ for $j<n$, this gives the same upper bound relative to $q_n$ for all sufficiently large $j<n$. The finitely many earlier levels contribute fixed indices, whose ratios to $q_n$ also tend to zero. Thus all marked indices are $o(q_n)$ uniformly. For distinct marked points their index difference has absolute value less than $q_n$ once $n$ is large. By \eqref{eq:best-approximation}, their distance is at least $\Delta_{n-1}$, giving the required length bound. If the partition consists of the sole atom $[0,1)$, the bound holds as well.

To estimate $K_n/q_n$, use $q_j/q_n\le 2^{-\lfloor(n-j)/2\rfloor}$ for $j<n$. For any fixed $N$, the sum of $|D_j|q_j/q_n$ over $j<N$ tends to zero and the remaining sum is at most $4\sup_{j\ge N}|D_j|$. Since $D_j\to0$ by \eqref{cond:weighted-digit-summability}, this proves $K_n/q_n\to0$.  We also show that $\sum_n |D_n|K_n/q_n<\infty$. Applying $2|D_nD_j|\le |D_n|^2+|D_j|^2$ and summing the geometric bound in both indices gives
\begin{equation}
\label{eq:three-break-slope-sum}
\sum_n |D_n|\frac{K_n}{q_n}
\le \frac12\sum_n\sum_{j<n}(|D_n|^2+|D_j|^2)2^{-\lfloor(n-j)/2\rfloor}
\le 4\sum_n |D_n|^2.
\end{equation}

For (ii), we compare $W_n$ with the sum obtained by replacing $\rho$ by $p_n/q_n$. By definition,
\[
W_n(x)=\sum_{k=1}^{q_n}w(x-k\rho),\qquad
\widetilde W_n(x)=\sum_{k=1}^{q_n}w\!\left(x-\frac{kp_n}{q_n}\right).
\]
Since $p_n$ and $q_n$ are relatively prime, the points $kp_n/q_n$ modulo one are the grid points of spacing $1/q_n$. The function $\widetilde W_n$ has slope $q_n$ between consecutive grid points and a unit downward jump at each grid point. It therefore differs from $w(q_nx)$ by a constant. Subtracting its mean gives a function of integral zero,
\[
G_n(x)=\widetilde W_n(x)-\int_{S^1}\widetilde W_n\,d\ell
=w(q_nx)-\frac12 .
\]
Each summand in both $W_n$ and $\widetilde W_n$ has mean $1/2$, so
\[
W_n-\int_{S^1}W_n\,d\ell-G_n=W_n-\widetilde W_n.
\]

To estimate this difference, use $w(x)=x-\lfloor x\rfloor$ in the $k$th pair of summands to write
\[
w(x-k\rho)-w\!\left(x-\frac{kp_n}{q_n}\right)
=-\frac{k\delta_n}{q_n}
+\left\lfloor x-\frac{kp_n}{q_n}\right\rfloor
-\lfloor x-k\rho\rfloor.
\]
The arguments of the floors differ by $k\delta_n/q_n$, whose absolute value is at most $\Delta_n$. The floors differ only when the interval between their arguments crosses an integer. In that case their difference has absolute value one and $x$ is within distance $\Delta_n$ of the grid point $kp_n/q_n$ modulo one. Let $\Theta_n$ be the union of the intervals of radius $\Delta_n$ centered at the grid points. Since $\Delta_n\le 1/q_n$, at most three grid points can be within distance $\Delta_n$ of any given $x$. Thus at most three floor differences can be nonzero, and summing over $k$ gives
\begin{equation}
\label{eq:three-break-grid-comparison}
\left|W_n(x)-\int_{S^1}W_n\,d\ell-G_n(x)\right|
\le q_n\Delta_n+3\mathbf1_{\Theta_n}(x).
\end{equation}
Since $|G_n|\le 1/2$ and $q_n\Delta_n\le1$, \eqref{eq:three-break-corrections} gives (ii) with $C_4=9/2$.

For the first estimate in (iii), we bound the weighted mass of $E_n$ on each atom $I$. Split $I$ at the grid points $kp_n/q_n\pmod 1$, using their representatives in the real coordinate on $I$. Every grid interval that meets the interior of $I$ is either wholly contained in $I$ or cut by an endpoint of $I$. Thus at most two grid intervals are only partly contained in $I$.

On a full grid interval $J\subset I$, the weight $f=e^{\tau x+\gamma}$ varies by a factor of at most $e^{|\tau|/q_n}\le e$ for large $n$, since $|\tau|\le2K_n$ and $K_n/q_n\to0$. Thus for a measurable subset $A\subset J$,
\[
\frac{\int_A f\,d\ell}{\int_J f\,d\ell}
\le \frac{\sup_J f}{\inf_J f}\,\frac{\ell(A)}{|J|}
\le e q_n\ell(A).
\]
We apply this estimate to $J\cap E_n$ and $J\cap\Theta_n$. If $Q_{n,k}$ meets $J$, its center lies within $R_n$ of $J$. The associated grid point is within $\Delta_n$ of the center, so it lies within $R_n+\Delta_n\le2/q_n$ of $J$ for large $n$. Enlarging $J$ by $2/q_n$ at each end gives an interval of length $5/q_n$ containing at most six grid points. Each corresponding $Q_{n,k}$ has length $2R_n$, so $\ell(J\cap E_n)\le12R_n$. Also, $J\cap\Theta_n$ lies within $\Delta_n$ of the two endpoints of $J$, so $\ell(J\cap\Theta_n)\le 2\Delta_n$. On full grid intervals we therefore have
\[
\int_{J\cap E_n}f\,d\ell\le 12e q_nR_n\int_J f\,d\ell,\qquad
\int_{J\cap\Theta_n}f\,d\ell\le 2e q_n\Delta_n\int_J f\,d\ell.
\]

For a grid interval $J$ only partly contained in $I$, we bound the weight by its maximum on the whole atom:
\[
\int_{I\cap J\cap E_n}f\,d\ell\le12R_n\sup_I f,\qquad
\int_{I\cap J\cap\Theta_n}f\,d\ell\le 2\Delta_n\sup_I f.
\]
To control $\sup_I f$, use $|I|\ge\Delta_{n-1}>1/(2q_n)$. Starting at the endpoint where $f$ attains its maximum in the closure of $I$, take the segment of length $1/(2q_n)$ inside $I$. On this segment $f\ge e^{-|\tau|/(2q_n)}\sup_I f\ge e^{-1/2}\sup_I f$. Hence
\begin{equation}
\label{eq:three-break-atom-weight-lower}
\int_I f\,d\ell\ge \frac{e^{-1/2}}{2q_n}\sup_I f .
\end{equation}
Using \eqref{eq:three-break-atom-weight-lower} to bound $\sup_I f$ on the at most two partial intervals and adding the full-interval estimates gives
\[
\int_{I\cap E_n}f\,d\ell\le C_5 q_nR_n\int_I f\,d\ell,\qquad
\int_{I\cap\Theta_n}f\,d\ell\le C_6 q_n\Delta_n\int_I f\,d\ell,
\]
where $C_5=12e+48e^{1/2}$ and $C_6=2e+8e^{1/2}$. This proves the first estimate of \eqref{eq:three-break-weighted}.

The second of these bounds also controls the error in replacing the centered $W_n$ by $G_n$. Multiplying \eqref{eq:three-break-grid-comparison} by $f$ and integrating over $I$ gives the first inequality below. The bound on the weighted mass of $I\cap\Theta_n$ gives the second.
\[
\begin{aligned}
\int_I f\left|W_n-\int_{S^1}W_n\,d\ell-G_n\right|\,d\ell
&\le q_n\Delta_n\int_I f\,d\ell+3\int_{I\cap\Theta_n}f\,d\ell\\
&\le (1+3C_6)q_n\Delta_n\int_I f\,d\ell.
\end{aligned}
\]

To estimate the weighted integral of $G_n$, we use its primitive
\[
\Psi_n(x)=\frac{w(q_nx)^2-w(q_nx)}{2q_n}.
\]
Between consecutive grid points, $w(q_nx)$ has derivative $q_n$, so $\Psi_n'=G_n$. The numerator vanishes at both ends of each grid interval, which makes $\Psi_n$ continuous across the grid. Also $\|\Psi_n\|_\infty\le1/(8q_n)$ and $|G_n|\le1/2$, so $\Psi_n$ is Lipschitz with constant $1/2$. An endpoint of $I$ of the form $r\rho\bmod1$ lies within $|r|\Delta_n/q_n$ of the grid point $rp_n/q_n\bmod1$. The proof of (i) showed that the marked indices satisfy $|r|=o(q_n)$ uniformly over the atoms. Thus $|r|\le q_n$ for large $n$, so $|\Psi_n|\le\Delta_n/2$ at the endpoints of $I$.

Write $a,b$ for the endpoints of $I$ in the chosen coordinate. Since $f'=\tau f$, integration by parts gives
\[
\int_I fG_n\,d\ell=[f\Psi_n]_{a}^{b}-\tau\int_I f\Psi_n\,d\ell.
\]
The endpoint term has absolute value at most $\Delta_n\sup_I f$, which by \eqref{eq:three-break-atom-weight-lower} is bounded by $2e^{1/2}q_n\Delta_n\int_I f\,d\ell$. The integral term is bounded by $|\tau|\int_I f\,d\ell/(8q_n)$. Adding the comparison error gives
\[
\left|\int_I f\left(W_n-\int_{S^1}W_n\,d\ell\right)d\ell\right|
\le \left(C_7q_n\Delta_n+\frac{|\tau|}{8q_n}\right)\int_I f\,d\ell,
\qquad C_7=2e^{1/2}+1+3C_6.
\]

We can now estimate the change caused by $\mathcal R_n$. By \eqref{eq:three-break-corrections}, the linear term in $e^{t\mathcal R_n}-1$ is
\[
t\mathcal R_n=-tD_n\left(W_n-\int_{S^1}W_n\,d\ell\right).
\]
The preceding estimate bounds its weighted integral by $|D_n|(C_7q_n\Delta_n+K_n/(4q_n))\int_I f\,d\ell$, since $|\tau|\le 2K_n$. Taylor's formula and (ii) give the remainder bound
\[
|e^{t\mathcal R_n}-1-t\mathcal R_n|
\le \tfrac12 C_4^2e^{C_4\sup_j|D_j|}|D_n|^2
\qquad(t=\pm1).
\]
The two bounds give the second estimate in \eqref{eq:three-break-weighted} with
\[
\eta_n=C_8\left(|D_n|^2+|D_n|q_n\Delta_n+|D_n|K_n/q_n\right),
\]
where $C_8$ depends only on $\sup_j|D_j|$. The first series converges by \eqref{cond:weighted-digit-summability}, and the third converges by \eqref{eq:three-break-slope-sum}. For the middle series, $|D_n|\le\max(|a_1|,|a_2|)B_n$ and $q_n\Delta_n\le1/k_{n+1}$, so \eqref{cond:digit-summability} gives convergence. Thus $\sum_n\eta_n<\infty$.
\end{proof}

To apply Lemma~\ref{lem:measure-reduction}, we need a transfer function whose exponential is integrable. We approximate the transfer function by partial sums of $\sum_n(\mathcal R_n+\mathcal P_n)$. The integral $Z_j$ records the mass of the exponential at that level. The next lemma allows us to test integrability by estimating how $Z_j$ changes from one level to the next.

Choose $n_0$ so that the estimates of Lemmas~\ref{lem:three-break-profile} and~\ref{lem:three-break-weighted} hold for $n\ge n_0$. For $j\ge n_0-1$ set
\[
S_j=\sum_{n=n_0}^{j}(\mathcal R_n+\mathcal P_n),
\qquad
Z_j=\int_{S^1}e^{S_j}\,d\ell ,
\]
with $S_{n_0-1}=0$.

\begin{lemma}
\label{lem:three-break-partial-integrals}
The sequence $(S_j)$ converges in measure to a function $S$ that is finite almost everywhere. There is a bounded function $v$ such that $S+v$ is a transfer function for \eqref{eq:log-slope}. Moreover,
\[
e^S\in L^1(\ell) \qquad\Longleftrightarrow\qquad \sup_{j\ge n_0-1} Z_j<\infty .
\]

\end{lemma}

\begin{proof}
We first show that the series $\sum_{n\ge n_0}\mathcal R_n$ converges in $L^2(\ell)$ and that $\sum_{n\ge n_0}\mathcal P_n$ converges almost everywhere. For $k\ge j\ge n_0-1$, write
\[
U_{j,k}=\sum_{n=j+1}^{k}\mathcal R_n,\qquad U_{j,j}=0.
\]
At a level $j<n\le k$, the exponent $tU_{j,n-1}$, with $t=\pm1$, is affine on each atom of $\mathcal A_n$ with slope of absolute value at most $K_n$. Applying the second inequality in \eqref{eq:three-break-weighted} with $f=e^{tU_{j,n-1}}$ on each atom and summing, we obtain
\[
\int_{S^1}e^{tU_{j,n}}\,d\ell
\le (1+\eta_n)\int_{S^1}e^{tU_{j,n-1}}\,d\ell.
\]
Iteration from $U_{j,j}=0$ bounds each of the two exponential integrals by $\prod_{n>j}(1+\eta_n)$. Since $x^2\le e^x+e^{-x}-2$ for real $x$, it follows that
\[
\int_{S^1}|U_{j,k}|^2\,d\ell
\le 2\left(\prod_{n>j}(1+\eta_n)-1\right).
\]
The right-hand side tends to zero as $j\to\infty$, uniformly in $k\ge j$, because $\sum_n\eta_n<\infty$. Thus the partial sums $\sum_{n=n_0}^{j}\mathcal R_n$ form a Cauchy sequence in $L^2(\ell)$.

$\mathcal P_n$ vanishes outside $E_n$ and $\sum_n\ell(E_n)\le 2\sum_n q_nR_n<\infty$ by Lemma~\ref{lem:three-break-profile}. By the Borel--Cantelli lemma, almost every point belongs to only finitely many $E_n$. Thus $\sum_n\mathcal P_n$ has only finitely many nonzero terms at almost every point. Adding the two limits gives the limit $S$ of $S_j$ in measure.

To obtain a transfer function from $S$, sum the identities of Lemma~\ref{lem:three-break-corrections} to get
\[
\mathcal L S_j=g^{(j+1)}-g^{(n_0)}.
\]
The rotation preserves $\ell$, so $S_j\circ R_\rho\to S\circ R_\rho$ in measure as well. Since $g^{(j+1)}\to g$ in $L^1(\ell)$, passing to the limit in measure gives $\mathcal L S=g-g^{(n_0)}$ almost everywhere. The finite sum
\[
v=\sum_{0\le n<n_0}(\mathcal R_n+\mathcal P_n)
\]
is bounded and satisfies $\mathcal L v=g^{(n_0)}$. Thus $\varphi=S+v$ solves \eqref{eq:log-slope}. The factor $e^v$ is bounded above and away from zero, so $e^\varphi$ and $e^S$ are integrable together.

If $(Z_j)$ is bounded, take a subsequence along which $S_j$ converges almost everywhere to $S$. Fatou's lemma applied to the exponentials along this subsequence gives $\int_{S^1}e^S\,d\ell\le \sup_j Z_j$.

For the converse, suppose $e^S\in L^1(\ell)$. For fixed $j$, write
\[
S-S_j=U_{j,\infty}+\sum_{n=j+1}^{\infty}\mathcal P_n
\quad\text{almost everywhere},\qquad
U_{j,\infty}=\lim_{k\to\infty}\sum_{n=j+1}^k\mathcal R_n
\quad\text{in }L^2(\ell).
\]
We seek a set on which $U_{j,\infty}\ge-1$ and $\sum_{n>j}\mathcal P_n=0$, so that $e^S\ge e^{-1}e^{S_j}$ there. To measure how much of $Z_j$ such a set carries, we use the probability measure
\[
d\nu_j=Z_j^{-1}e^{S_j}\,d\ell.
\]

We first bound $\nu_j(\{U_{j,\infty}<-1\})$. For $j<n\le k$, apply the second inequality in \eqref{eq:three-break-weighted} on each atom of $\mathcal A_n$ with $f=e^{S_j+tU_{j,n-1}}$, where $t=\pm1$. The slopes of $S_j$ and $tU_{j,n-1}$ have absolute value at most $K_n$ there, so the slope of their sum has absolute value at most $2K_n$. Summing over the atoms gives
\[
\int_{S^1}e^{S_j+tU_{j,n}}\,d\ell
\le (1+\eta_n)\int_{S^1}e^{S_j+tU_{j,n-1}}\,d\ell .
\]
Iterating from $U_{j,j}=0$ and dividing by $Z_j$ gives
\[
\int_{S^1}e^{tU_{j,k}}\,d\nu_j\le \prod_{n>j}(1+\eta_n),
\qquad t=\pm1.
\]
For fixed $j$, the convergence $U_{j,k}\to U_{j,\infty}$ in $L^2(\ell)$ gives a subsequence converging $\ell$-almost everywhere and hence $\nu_j$-almost everywhere. On $\{U_{j,\infty}<-1\}$ we have $|U_{j,\infty}|^2\ge1$. Using $x^2\le e^x+e^{-x}-2$ and Fatou's lemma, we obtain
\[
\nu_j\bigl(\{U_{j,\infty}<-1\}\bigr)
\le \int_{S^1}|U_{j,\infty}|^2\,d\nu_j
\le 2\left(\prod_{n>j}(1+\eta_n)-1\right).
\]

To control $\sum_{n>j}\mathcal P_n$, recall that $\mathcal P_n=0$ outside $E_n$. For each $n>j$, apply the first inequality in \eqref{eq:three-break-weighted} with $f=e^{S_j}$. Summing over the atoms and dividing by $Z_j$ yields $\nu_j(E_n)\le C_5q_nR_n$, and hence
\[
\nu_j\Bigl(\bigcup_{n>j}E_n\Bigr)\le C_5\sum_{n>j}q_nR_n.
\]
Set
\[
\Omega_j=\{U_{j,\infty}\ge-1\}\setminus\bigcup_{n>j}E_n.
\]
The two probability bounds give $\nu_j(\Omega_j)\to1$ as $j\to\infty$. On $\Omega_j$, every $\mathcal P_n$ with $n>j$ vanishes, so $S-S_j=U_{j,\infty}\ge-1$ almost everywhere there. It follows that
\[
\int_{S^1}e^S\,d\ell
\ge e^{-1}\int_{\Omega_j}e^{S_j}\,d\ell
= e^{-1}Z_j\nu_j(\Omega_j).
\]
Since $\nu_j(\Omega_j)\ge1/2$ for all sufficiently large $j$, this gives $Z_j\le2e\int_{S^1}e^S\,d\ell$ for those $j$. The finitely many remaining $Z_j$ are finite because each $S_j$ is bounded.

\end{proof}

Lemma~\ref{lem:three-break-partial-integrals} reduces integrability to boundedness of $(Z_n)$. To study $Z_n-Z_{n-1}$, we first add $\mathcal R_n$ to $S_{n-1}$ and then add $\mathcal P_n$. We denote by $P_n$ the increase from the points where $\mathcal P_n>0$. The second inequality in \eqref{eq:three-break-weighted} controls the change from $\mathcal R_n$. The first controls the negative contribution from $\mathcal P_n$ on $E_n$.

At levels with $s(-1)^n=-1$, \eqref{eq:three-break-profile-mass} gives the scale $\Delta_n(e^{h_n}-1)$ for the unweighted integral on each $Q_{n,k}$. Dividing this scale by the grid interval length $1/q_n$ gives $\lambda_n$, the factor we will use to compare $P_n$ with $Z_{n-1}$. For $n\ge n_0$, put
\begin{equation}
\label{eq:three-break-Pn-lambda}
P_n=\int_{S^1} e^{S_{n-1}+\mathcal R_n}(e^{\mathcal P_n}-1)_+\,d\ell,
\qquad
\lambda_n=q_n\Delta_n(e^{h_n}-1).
\end{equation}

\begin{lemma}
\label{lem:three-break-increments}
The following assertions hold.
\begin{enumerate}
\renewcommand{\labelenumi}{(\roman{enumi})}
\item There is a nonnegative sequence $(\xi_n)_{n\ge n_0}$ with $\sum_{n\ge n_0}\xi_n<\infty$ such that, for $n\ge n_0$,
\begin{equation}
\label{eq:three-break-increments}
|Z_n-Z_{n-1}-P_n|\le\xi_n Z_{n-1}.
\end{equation}
Moreover, $\inf_{n\ge n_0-1}Z_n>0$, and $\sup_{n\ge n_0-1}Z_n<\infty$ if and only if $\sum_{n\ge n_0}P_n<\infty$.
\item There are constants $C_{10},C_{11}>0$, depending only on $a_1,a_2$ and $\sup_j|D_j|$, such that for all sufficiently large $n$,
\begin{equation}
\label{eq:three-break-increment-upper}
P_n\le
\begin{cases}
C_{10}\lambda_n Z_{n-1}, &s(-1)^n=-1,\\
C_{11}q_nR_n Z_{n-1}, &s(-1)^n=1 .
\end{cases}
\end{equation}
\end{enumerate}

\end{lemma}

\begin{proof}
To prove (i), we use $S_n=S_{n-1}+\mathcal R_n+\mathcal P_n$ and separate the effects of the two corrections to obtain
\[
\begin{aligned}
Z_n-Z_{n-1}
={}&\int_{S^1}e^{S_{n-1}}(e^{\mathcal R_n}-1)\,d\ell\\
&+\int_{S^1}e^{S_{n-1}+\mathcal R_n}(e^{\mathcal P_n}-1)\,d\ell .
\end{aligned}
\]
Put $f=e^{S_{n-1}}$. By \eqref{eq:previous-corrections-slope}, its exponent is affine on each atom of $\mathcal A_n$ with slope of absolute value at most $K_n$. Applying the second inequality in \eqref{eq:three-break-weighted} with $t=1$ on each atom and summing bounds the absolute value of the first integral by $\eta_n Z_{n-1}$.

By \eqref{eq:three-break-Pn-lambda}, the positive part in the second integral contributes $P_n$. Since $\mathcal P_n=0$ outside $E_n$, we have $(1-e^{\mathcal P_n})_+\le\mathbf1_{E_n}$. Lemma~\ref{lem:three-break-weighted} gives the uniform bound $e^{\mathcal R_n}\le C_9$, where $C_9=\exp(C_4\sup_j|D_j|)$. Applying the first inequality in \eqref{eq:three-break-weighted} on each atom with weight $f$ gives
\[
\int_{S^1}e^{S_{n-1}+\mathcal R_n}(1-e^{\mathcal P_n})_+\,d\ell
\le C_9\int_{E_n}f\,d\ell
\le C_9C_5q_nR_n Z_{n-1}.
\]
This proves \eqref{eq:three-break-increments} with $\xi_n=\eta_n+C_9C_5q_nR_n$. The series $\sum_{n\ge n_0}\xi_n$ converges by Lemmas~\ref{lem:three-break-profile} and~\ref{lem:three-break-weighted}.

Since $P_n\ge0$, \eqref{eq:three-break-increments} gives $Z_n\ge(1-\xi_n)Z_{n-1}$. Choose $n_1\ge n_0$ so that $\xi_n\le1/2$ for all $n\ge n_1$. The product $\prod_{n\ge n_1}(1-\xi_n)$ is positive since $\sum_{n\ge n_1}\xi_n<\infty$. Iterating from $Z_{n_1-1}>0$ gives a uniform positive lower bound for $n\ge n_1$. The finitely many earlier $Z_n$ are also positive.

If $(Z_n)$ is bounded, summing \eqref{eq:three-break-increments} in the direction that bounds $P_n$ above gives
\[
\sum_{n=n_0}^{N}P_n
\le Z_N-Z_{n_0-1}+\sum_{n=n_0}^{N}\xi_n Z_{n-1}.
\]
The right-hand side is bounded uniformly in $N$, so $\sum_{n\ge n_0}P_n<\infty$. Conversely, if this series converges, we iterate $Z_n\le(1+\xi_n)Z_{n-1}+P_n$. Since every factor $1+\xi_n$ is at least one, this yields
\[
Z_N\le
\left(Z_{n_0-1}+\sum_{n=n_0}^{N}P_n\right)
\prod_{n=n_0}^{N}(1+\xi_n).
\]
Both factors are bounded uniformly in $N$.

For (ii), we continue to use $f=e^{S_{n-1}}$ and the bound $e^{\mathcal R_n}\le C_9$. When $s(-1)^n=1$, Lemma~\ref{lem:three-break-profile} gives $(e^{\mathcal P_n}-1)_+\le(e^{C_1}-1)\mathbf1_{E_n}$. The first inequality in \eqref{eq:three-break-weighted}, summed over the atoms, therefore gives
\[
P_n\le C_9 C_5(e^{C_1}-1)q_nR_n Z_{n-1}.
\]
This is the second bound in \eqref{eq:three-break-increment-upper} with $C_{11}=C_9 C_5(e^{C_1}-1)$.

Now suppose $s(-1)^n=-1$. If $B_n=0$, then $P_n=0$, so assume $B_n>0$. We first estimate the unweighted integral of $(e^{\mathcal P_n}-1)_+$ on a grid interval $J$ of length $1/q_n$. If $Q_{n,k}$ meets $J$, the associated grid point $kp_n/q_n$ modulo one is within $R_n+\Delta_n\le2/q_n$ of $J$ for large $n$. As in Lemma~\ref{lem:three-break-weighted}, there are at most six such grid points. Since $\mathcal P_n$ vanishes outside $E_n$, summing \eqref{eq:three-break-profile-mass} over the intervals that meet $J$ gives
\[
\int_J(e^{\mathcal P_n}-1)_+\,d\ell
\le 6C_2\Delta_n(e^{h_n}-1).
\]

To insert the weight $f$, split each atom $I$ of $\mathcal A_n$ at the grid points. On a full grid interval $J\subset I$, $f$ varies by a factor of at most $e$ for large $n$, since $K_n/q_n\to0$. Thus $\sup_J f\le e q_n\int_J f\,d\ell$, and
\[
\int_J f(e^{\mathcal P_n}-1)_+\,d\ell
\le 6eC_2\lambda_n\int_J f\,d\ell.
\]
On either of the at most two partial grid intervals, the same unweighted estimate for $J$ bounds the integral over $I\cap J$ by $6C_2\Delta_n(e^{h_n}-1)\sup_I f$. By \eqref{eq:three-break-atom-weight-lower}, this is at most $12e^{1/2}C_2\lambda_n\int_I f\,d\ell$. Summing the full and partial contributions on each atom, then summing over the atoms and using $e^{\mathcal R_n}\le C_9$, gives the first bound in \eqref{eq:three-break-increment-upper} with $C_{10}=6C_9C_2(e+4e^{1/2})$.

\end{proof}

The upper bounds in \eqref{eq:three-break-increment-upper} are used for sufficiency. For necessity,  we use a lower bound to deduce $\sum_{n:\,s(-1)^n=-1}\lambda_n<\infty$ from $\sum_n P_n<\infty$. At such a level, Lemma~\ref{lem:three-break-profile} bounds the unweighted integral on each $Q_{n,k}$ from below when $h_n\ge H_*$. To turn this into a weighted bound, we use the earlier weight $e^{S_{n-N-1}}$ and count the intervals $Q_{n,k}$ on which $\mathcal P_{n-N},\ldots,\mathcal P_{n-1}$ all vanish.

\begin{lemma}
\label{lem:three-break-increment-lower}
Fix an integer $N\ge26$. There is a constant $c_2>0$ such that for all sufficiently large $n$ with $s(-1)^n=-1$ and $h_n\ge H_*$,
\begin{equation}
\label{eq:three-break-increment-lower}
P_n\ge c_2\lambda_n Z_{n-N-1}.
\end{equation}
The constant $c_2$ depends only on $N$, $a_1,a_2$, and $\sup_j|D_j|$.

\end{lemma}

\begin{proof}
On each atom $I$ of $\mathcal A_{n-N}$, we first choose an interval where the weight $f=e^{S_{n-N-1}}$ is comparable to its supremum on $I$. In the real coordinate on $I$, write $f(x)=e^{\tau x+\gamma}$ with $|\tau|\le K_{n-N}$. Let $J\subset I$ adjoin the endpoint where the continuous extension of $f$ to the closure of $I$ attains $\sup_I f$. Take its length to be
\[
d=\min\{|I|,|\tau|^{-1}\}
\]
when $\tau\ne0$, and take $J=I$ and $d=|I|$ when $\tau=0$. At distance $r$ from the chosen endpoint, $f$ equals $\sup_I f\,e^{-|\tau|r}$. On $J$ the exponent decreases by at most one. On $I$, the integral of $e^{-|\tau|r}$ over $0\le r\le |I|$ is bounded by $|I|$ and, when $\tau\ne0$, by $|\tau|^{-1}$. Hence
\[
f\ge e^{-1}\sup_I f\quad\text{on }J,\qquad
\int_I f\,d\ell\le d\sup_I f.
\]

\emph{Claim~1.} For all sufficiently large $n$, each $J$ contains at least $\tfrac12 q_nd$ full intervals $Q_{n,k}$ disjoint from $\bigcup_{j=n-N}^{n-1}E_j$.

We first use Claim~1 to derive the lower bound for $P_n$.

On each of the intervals $Q_{n,k}$ in Claim~1, $\mathcal P_j$ vanish for $n-N\le j<n$. Hence
\[
e^{S_{n-1}+\mathcal R_n}
=f\exp\left(\sum_{j=n-N}^{n}\mathcal R_j\right)
\ge e^{-1}C_9^{-(N+1)}\sup_I f ,
\]
where $C_9=\exp(C_4\sup_j|D_j|)$ as in the proof of Lemma~\ref{lem:three-break-increments}. When $s(-1)^n=-1$ and $h_n\ge H_*$, Lemma~\ref{lem:three-break-profile} gives
\[
\int_{Q_{n,k}}(e^{\mathcal P_n}-1)_+\,d\ell
\ge c_1\Delta_n(e^{h_n}-1).
\]
The intervals are disjoint, and the integrand defining $P_n$ in \eqref{eq:three-break-Pn-lambda} is nonnegative. Multiplying the two bounds and summing over the intervals from Claim~1 gives
\[
\int_I e^{S_{n-1}+\mathcal R_n}(e^{\mathcal P_n}-1)_+\,d\ell
\ge c_2\lambda_n d\sup_I f
\ge c_2\lambda_n\int_I f\,d\ell,
\]
where $c_2=\tfrac12 c_1 e^{-1}C_9^{-(N+1)}$. Summing over the atoms of $\mathcal A_{n-N}$ gives \eqref{eq:three-break-increment-lower} once Claim~1 is proved.

It remains to prove Claim~1.
By Lemma~\ref{lem:three-break-weighted}, for large $n$ we have $|I|\ge \Delta_{n-N-1}>1/(2q_{n-N})$ and $|\tau|\le K_{n-N}\le q_{n-N}$. Thus $d\ge1/(2q_{n-N})$. Since $q_{m+2}\ge 2q_m$, it follows that
\[
q_nd\ge \tfrac12\,2^{\lfloor N/2\rfloor}.
\]

First count the full intervals $Q_{n,k}$ contained in $J$. The center $k\rho$ of $Q_{n,k}$ lies within $\Delta_n$ of the corresponding grid point $kp_n/q_n$ modulo one. Thus every grid point inside $J$ at distance greater than $R_n+\Delta_n$ from both endpoints gives a full interval $Q_{n,k}\subset J$. An interval of length $u$ contains at least $q_nu-2$ grid points. After trimming $J$ by $R_n+\Delta_n$ at each end, the count is therefore at least $q_nd-2q_n(R_n+\Delta_n)-2$. As $q_nR_n\to0$ and $q_n\Delta_n\le1$, there are at least $q_nd-6$ full intervals for large $n$.

We discard a full $Q_{n,k}$ if it meets $E_j$ for some $n-N\le j<n$ with $B_j>0$. To estimate how many intervals are discarded at one such level $j$, put $r_j=R_j+R_n$. If $Q_{j,\ell}$ meets a full $Q_{n,k}\subset J$, its center lies within $r_j$ of $J$. These centers are separated by at least $\Delta_{j-1}>1/(2q_j)$. Counting them in the interval obtained by extending $J$ by $r_j$ at each end gives at most $2q_j(d+2r_j)+2$ centers. Since $q_jr_j\le q_jR_j+q_nR_n\to0$ uniformly over these levels for fixed $N$, this is at most $6(q_jd+1)$ for large $n$.

Fix an old interval $Q_{j,\ell}$ with center $\ell\rho$. If a new interval $Q_{n,k}$ meets $Q_{j,\ell}$, their centers are at distance at most $r_j$. Since $k\rho$ is within $\Delta_n$ of its grid point $kp_n/q_n$ modulo one, that grid point lies within $r_j+\Delta_n$ of $\ell\rho$. Their number is at most $2q_n(r_j+\Delta_n)+2\le4(1+q_n r_j)$.
There are at most $6(q_jd+1)$ old intervals $Q_{j,\ell}$ to consider. Each can meet at most $4(1+q_nr_j)$ of the full intervals $Q_{n,k}\subset J$. Thus the product bounds the number of full intervals discarded at level $j$. Dividing by $q_nd$ gives
\begin{equation}
\label{eq:three-break-count}
\frac{6(q_jd+1)\,4(1+q_n r_j)}{q_nd}
=24\left(q_jr_j+\frac{r_j}{d}+\frac{q_j}{q_n}+\frac{1}{q_nd}\right).
\end{equation}

For fixed $N$, the first three terms in \eqref{eq:three-break-count} tend to zero as $n\to\infty$, uniformly over $I$ and the levels $j$ being counted. The bound on $q_jr_j$ was given above. For the second term, $d\ge1/(2q_{n-N})$ gives
\[
\frac{r_j}{d}\le 2q_jR_j+2q_nR_n\longrightarrow0 .
\]
For the third term, $B_j\ge1$ at each of these levels, so
\[
\frac{q_j}{q_n}\le\frac{q_j}{q_{j+1}}\le\frac1{k_{j+1}}
\le\frac{B_j}{k_{j+1}}\longrightarrow0
\]
by \eqref{cond:digit-summability}. The initial count has a relative loss of at most $6/(q_nd)$, and the last term of \eqref{eq:three-break-count} contributes at most $24N/(q_nd)$ after summation. For $N\ge26$, the combined relative loss from these two terms is at most $2(6+24N)2^{-\lfloor N/2\rfloor}\le1/4$. Indeed, this expression is less than $1/4$ at $N=26$ and $N=27$ and decreases when $N$ increases by two. With this $N$ fixed, take $n$ large enough that the sum of the first three terms, including the factor $24$, is at most $1/4$. The total loss is then at most $\tfrac12 q_nd$, so at least $\tfrac12 q_nd$ full intervals in each $J$ are disjoint from $\bigcup_{j=n-N}^{n-1}E_j$. This proves Claim~1.

\end{proof}

\begin{proof}[Completion of the proof of Lemma~\ref{lem:three-break-integrability}]

By Lemma~\ref{lem:three-break-partial-integrals}, there is a transfer function of the form $S+v$ with $v$ bounded. Any other transfer function differs from $S+v$ by a constant almost everywhere. Thus the exponential of any transfer function is integrable exactly when $e^S\in L^1(\ell)$. Also, the definition of $\lambda_n$ in \eqref{eq:three-break-Pn-lambda} and the continued-fraction bounds in \eqref{eq:proof-cf} give, for $n\ge\max\{1,n_0\}$,
\[
\frac{e^{h_n}-1}{3k_{n+1}}\le \lambda_n\le \frac{e^{h_n}-1}{k_{n+1}}.
\]
Consequently, \eqref{cond:three-break-exponential} is equivalent to the convergence of $\sum_{\substack{n\ge n_0\\s(-1)^n=-1}}\lambda_n$. Both convergence tests concern the tails of the series.

Suppose first that \eqref{cond:three-break-exponential} holds. By \eqref{eq:three-break-increments} in Lemma~\ref{lem:three-break-increments}, $Z_n\le(1+\xi_n)Z_{n-1}+P_n$. Using the two upper bounds for $P_n$ in \eqref{eq:three-break-increment-upper}, we obtain for all sufficiently large $n$
\[
Z_n\le (1+\xi_n+\beta_n)Z_{n-1},
\qquad
\beta_n=
\begin{cases}
C_{10}\lambda_n, &s(-1)^n=-1,\\
C_{11}q_nR_n, &s(-1)^n=1.
\end{cases}
\]
The terms of $\beta_n$ from the first case are summable by \eqref{cond:three-break-exponential} and the comparison above. Those from the second case are summable by Lemma~\ref{lem:three-break-profile}. Since $\sum_n\xi_n<\infty$ as well, we may choose a starting index $M$ and iterate the inequality to obtain, for $n\ge M$,
\[
Z_n\le Z_{M-1}\prod_{j=M}^n(1+\xi_j+\beta_j)
\le Z_{M-1}\exp\left(\sum_{j\ge M}(\xi_j+\beta_j)\right).
\]
Thus $(Z_n)$ is bounded, and Lemma~\ref{lem:three-break-partial-integrals} gives $e^S\in L^1(\ell)$.

Conversely, suppose $e^S\in L^1(\ell)$. Lemma~\ref{lem:three-break-partial-integrals} gives $\sup_n Z_n<\infty$. By Lemma~\ref{lem:three-break-increments}, it follows that $\sum_{n\ge n_0}P_n<\infty$ and that $z_*:=\inf_{n\ge n_0-1}Z_n>0$. Fix $N\ge26$. For all sufficiently large $n$ with $s(-1)^n=-1$ and $h_n\ge H_*$, Lemma~\ref{lem:three-break-increment-lower} gives
\[
P_n\ge c_2\lambda_n Z_{n-N-1}\ge c_2 z_*\lambda_n .
\]
Thus the sum of $\lambda_n$ over these indices is finite.

At the remaining indices with $s(-1)^n=-1$ and $h_n<H_*$, we have $\lambda_n=0$ if $B_n=0$. Otherwise $B_n\ge1$, so $q_n\Delta_n\le1/k_{n+1}$ for $n\ge1$ gives
\[
\lambda_n
\le (e^{H_*}-1)q_n\Delta_n
\le (e^{H_*}-1)\frac{B_n}{k_{n+1}} .
\]
These terms are summable by \eqref{cond:digit-summability}. Together with the estimate for $h_n\ge H_*$, this proves $\sum_{\substack{n\ge n_0\\s(-1)^n=-1}}\lambda_n<\infty$, and the lower bound in the comparison gives \eqref{cond:three-break-exponential}.
\end{proof}

\subsection{Proofs of the corollaries}
\begin{proof}[Proof of Corollary~\ref{cor:two-break-orbits}]
Suppose that $\mu\sim\ell$ and take expansions satisfying \eqref{cond:digit-summability} and \eqref{cond:weighted-digit-summability} by Theorem~\ref{thm:three-break}. If one of $u_1,u_2$ belongs to $G_\rho$, its digits eventually vanish by Lemma~\ref{lem:digit-tails}. Then $D_n\to0$ forces the other sequence of integer digits to vanish eventually as well. If $u_1,u_2$ lie on the same rotation orbit, Lemma~\ref{lem:digit-tails} gives $b_{1,n}=b_{2,n}$ for all sufficiently large $n$. On those indices $D_n=(a_1+a_2)b_{1,n}$, and $a_1+a_2=-a_0\ne0$, so again both sequences eventually vanish. These cases exhaust the ways in which two breaks can lie on the same orbit. In either case both coordinates belong to $G_\rho$, since a finite sum of integer multiples of $\delta_n$ lies in $G_\rho$. Thus exactly two break orbits are incompatible with $\mu\sim\ell$, and Theorem~\ref{thm:three-break} gives $\mu\perp\ell$.
\end{proof}

\begin{proof}[Proof of Corollary~\ref{cor:bounded-type}]
Assume first that $\mu\sim\ell$. When $(k_{n+1})$ is bounded, \eqref{cond:digit-summability} forces both digit sequences to have finite support. Hence $u_1,u_2\in G_\rho$, so all three breaks lie on one orbit. Conversely, if the breaks lie on one orbit, write $u_i\equiv c_i\rho\pmod 1$ with $c_i\in\mathbb Z$ for $i=1,2$. Taking $b_{i,0}=c_i$ and $b_{i,n}=0$ for $n\ge1$ gives \eqref{eq:ostrowski-expansion} since $\delta_0=\rho$. All three series in Theorem~\ref{thm:three-break} then converge, so $\mu\sim\ell$.
\end{proof}

\begin{proof}[Proof of Corollary~\ref{cor:bounded-height-parity}]
Necessity follows from Theorem~\ref{thm:three-break}. Conversely, suppose that the expansions satisfy \eqref{cond:digit-summability} and \eqref{cond:weighted-digit-summability}. Since $k_{n+1}$ is bounded on the indices with $s(-1)^n=-1$, \eqref{cond:digit-summability} implies $b_{1,n}=b_{2,n}=0$ for all but finitely many of those indices. Then $h_n=0$ at all but finitely many indices in \eqref{cond:three-break-exponential}, so the same theorem gives $\mu\sim\ell$.
\end{proof}

\begin{proof}[Proof of Corollary~\ref{cor:rational-log-jumps}]
Put $w=m_1u_1+m_2u_2$ in $S^1$. The definitions of $w$ and $v$ and the identity $m_1r_1+m_2r_2=1$ give
\[
u_1=r_1w+m_2v,\qquad u_2=r_2w-m_1v\qquad\text{in }S^1.
\]

Suppose first that $\mu\sim\ell$ and choose expansions as in Theorem~\ref{thm:three-break}. The digits $m_1b_{1,n}+m_2b_{2,n}$ represent $w$. Since
\[
D_n=\frac{a_1}{m_1}(m_1b_{1,n}+m_2b_{2,n})\longrightarrow0,
\]
these integer digits vanish for all sufficiently large $n$. Hence $w\in G_\rho$. The digits $d_n=r_2b_{1,n}-r_1b_{2,n}$ represent $v$ and satisfy $\sum_{n\ge0}|d_n|/k_{n+1}<\infty$ by \eqref{cond:digit-summability}. For sufficiently large $n$, the relation $m_1b_{1,n}+m_2b_{2,n}=0$ gives
\[
b_{1,n}=m_2d_n,\qquad b_{2,n}=-m_1d_n.
\]
It follows that $h_n=m_2|a_1|\,|d_n|$ at those indices, using $m_2|a_1|=m_1|a_2|$. The second series in the corollary therefore converges by \eqref{cond:three-break-exponential}.

Conversely, suppose that $w\in G_\rho$ and that the digits $d_n$ of $v$ satisfy the two series conditions in the corollary. Choose $c\in\mathbb Z$ with $w\equiv c\rho\pmod 1$ and set $c_0=c$ and $c_n=0$ for $n\ge1$. Then $w\equiv\sum_{n\ge0}c_n\delta_n\pmod 1$. Take
\[
b_{1,n}=r_1c_n+m_2d_n,\qquad b_{2,n}=r_2c_n-m_1d_n .
\]
These digits represent $u_1,u_2$ by the identities above, and the first series for $d_n$ gives \eqref{cond:digit-summability}. For $n\ge1$, $m_1b_{1,n}+m_2b_{2,n}=0$, so $D_n=0$ and \eqref{cond:weighted-digit-summability} holds. Also $h_n=m_2|a_1|\,|d_n|$ for $n\ge1$, so the second series for $d_n$ gives \eqref{cond:three-break-exponential}. Hence $\mu\sim\ell$ by Theorem~\ref{thm:three-break}.
\end{proof}

\section{Proofs of the lemmas for finitely many breaks}
\label{sec:finite-break-lemma-proofs}

\begin{proof}[Proof of Lemma~\ref{lem:finite-break-transfer}]
For a finite number of breaks, $g$ is a step function with jumps $a_i$ at $u_i$, and the zero-mean identity \eqref{eq:log-slope-zero-mean} holds by the same result of Herman \cite[VI.(1.1)]{herman}. We follow the proof of Lemma~\ref{lem:three-break-transfer} and verify how the one-block condition extends to $m$ breaks.

Suppose first that $\varphi$ solves \eqref{eq:log-slope}. For each $t\in\mathbb R$, exponentiating the equation gives
\[
e^{2\pi itg}=\frac{U_t}{U_t\circ R_\rho},
\qquad U_t=e^{-2\pi it\varphi}.
\]
For each nonempty proper $J\subset\{0,\ldots,m-1\}$, put $a_J=\sum_{i\in J}a_i$. By \eqref{cond:jump-subsets}, each $a_J$ is nonzero. Hence the set
\[
\mathcal E
=\bigcup_{\varnothing\ne J\subsetneq\{0,\ldots,m-1\}}
a_J^{-1}\mathbb Z
\]
is countable. For $t\notin\mathcal E$, Theorem~\ref{thm:gp} applied to $tg$ with phase zero gives a single block containing all $m$ indices. With base $u_0=0$, it supplies expansions of $u_1,\ldots,u_{m-1}$ satisfying \eqref{cond:digit-summability}. The digits for $u_0$ are eventually zero by Lemma~\ref{lem:digit-tails}, so we set $b_{0,n}=0$ when testing the square sum. We obtain
\begin{equation}
\label{eq:finite-break-modular-square}
\sum_{n\ge0}\|tD_n\|^2<\infty,
\qquad D_n=\sum_{i=0}^{m-1}a_i b_{i,n}.
\end{equation}

The digits supplied by Theorem~\ref{thm:gp} can depend on $t$. Choose $t_*\in(0,1)\setminus\mathcal E$ and denote the digits obtained at $t_*$ by $b_{i,n}$. For another $t\notin\mathcal E$, write $b_{i,n}(t)$ for the digits obtained at $t$. For each $i$, both sequences represent $u_i$ and satisfy \eqref{cond:digit-summability}. Lemma~\ref{lem:digit-tails} therefore gives an index $n_{0,i}(t)$ such that
\[
b_{i,n}(t)=b_{i,n}\qquad\text{for all }n>n_{0,i}(t).
\]
For $n>\max_{1\le i<m}n_{0,i}(t)$, these equalities hold for all coordinates at once. Thus \eqref{eq:finite-break-modular-square} holds for every $t\notin\mathcal E$ with the same sequence $D_n=\sum_i a_i b_{i,n}$ fixed at $t_*$.

Now $\|tD_n\|^2\to0$ for almost every $t\in[0,1]$. The averaging argument in the proof of Lemma~\ref{lem:three-break-transfer} gives $D_n\to0$. Hence $\|t_*D_n\|=t_*|D_n|$ for all sufficiently large $n$. The square sum in \eqref{eq:finite-break-modular-square} at $t_*$ now gives \eqref{cond:weighted-digit-summability}.

Conversely, assume \eqref{cond:digit-summability} and \eqref{cond:weighted-digit-summability}. For each $t\ne0$, take all $m$ indices as a single block in the sufficient part of Theorem~\ref{thm:gp}. The jump sum of this block is $t\sum_{i=0}^{m-1}a_i=0$. If we change the base from $u_0$ to $u_j$, the digits $b_{i,n}-b_{j,n}$  represent $u_i-u_j$. By the triangle inequality, the series $\sum_{n\ge0}|b_{i,n}-b_{j,n}|/k_{n+1}$ in (ii) of Theorem~\ref{thm:gp} converges. For these digits,
\[
t\sum_{i=0}^{m-1}a_i(b_{i,n}-b_{j,n})
=tD_n-tb_{j,n}\sum_{i=0}^{m-1}a_i
=tD_n.
\]
The second series in (ii) converges by \eqref{cond:weighted-digit-summability}, since
\[
\sum_{n\ge0}\|tD_n\|^2
\le t^2\sum_{n\ge0}|D_n|^2<\infty.
\]
The same finite choice $K=\sum_{n\ge0}[tD_n]q_n$ as in Lemma~\ref{lem:three-break-transfer} gives phase zero for every base. This yields the multiplicative solutions for every $t\ne0$, and $U_0=1$ gives the solution for $t=0$. Applying the Moore--Schmidt argument from the proof of Lemma~\ref{lem:three-break-transfer} gives a real solution of \eqref{eq:log-slope}.
\end{proof}

We follow the order of Section~\ref{sec:three-break-exponential-proof} to extend Lemma~\ref{lem:three-break-integrability} to finitely many breaks. Fix expansions satisfying \eqref{cond:digit-summability} and \eqref{cond:weighted-digit-summability}.

The construction in Lemma~\ref{lem:three-break-corrections} applies term by term, with the sum now running over $1\le i<m$. We check the support bounds of Lemma~\ref{lem:three-break-profile}(i) and the atom lengths and slopes used in \eqref{eq:three-break-weighted}. Once these bounds are in place, the convergence and integrability argument of Lemma~\ref{lem:three-break-partial-integrals} and the increment estimate of Lemma~\ref{lem:three-break-increments}(i) apply. The interval count in Claim~1 of Lemma~\ref{lem:three-break-increment-lower} also applies, since it uses the positions and sizes of the intervals and the preceding atom and slope bounds.

The estimates in Lemma~\ref{lem:three-break-profile}(ii) and (iii) use the signs of the two digits and the common sign of $a_1,a_2$. For finitely many breaks, we use $V_n^+$ and $V_n^-$ and bound $\int_{Q_{n,k}}(e^{\mathcal P_n}-1)_+\,d\ell$ in terms of $\mathcal M_n$. Lemma~\ref{lem:finite-break-profile-mass} proves these bounds. Lemma~\ref{lem:finite-break-Pn} then uses them in the grid estimate of Lemma~\ref{lem:three-break-increments}(ii) and the interval count of Lemma~\ref{lem:three-break-increment-lower} to obtain the upper and lower bounds for $P_n$.

We first derive the correction identity of Lemma~\ref{lem:three-break-corrections} for finitely many breaks.
We have
\[
g=\sum_{i=1}^{m-1}a_i(\mathsf S_{u_i}-I)w,
\]
since the right-hand side has the same jumps and mean as $g$. Use $M_{i,n}=\sum_{j<n}b_{i,j}q_j$ and the operators of Lemma~\ref{lem:three-break-corrections}. The operator identities in that proof apply to each summand, giving
\begin{equation}
\label{eq:finite-break-corrections}
\begin{aligned}
\mathcal R_n&=-D_n\left(W_n-\int_{S^1}W_n\,d\ell\right),\\
\mathcal P_n&=(-1)^{n+1}\sum_{i=1}^{m-1}a_i
             \sum_j^{[b_{i,n}]}\mathsf C_{M_{i,n}+jq_n}\mathbf1_{J_n}.
\end{aligned}
\end{equation}
These formulas give $\mathcal L(\mathcal R_n+\mathcal P_n)=g^{(n+1)}-g^{(n)}$, where $g^{(n)}$ uses the truncated coordinates $M_{i,n}\rho$. We have $g^{(0)}=0$ and $g^{(n)}\to g$ in $L^1(\ell)$.

We next verify the support bounds in Lemma~\ref{lem:three-break-profile}(i). Put $B_n=\sum_{i=1}^{m-1}|b_{i,n}|$ and $R_n=4B_n\Delta_n$. For $B_n>0$, let $Q_{n,k}$ be the interval of radius $R_n$ about $k\rho$, $1\le k\le q_n$, and let $E_n$ be their union. Set $E_n=\varnothing$ when $B_n=0$. By Lemma~\ref{lem:digit-tails}, $|M_{i,n}|<q_n$ for every $i$ once $n$ is large. The translate indices then satisfy $|r|\le(1+B_n)q_n$, and writing $r=k+tq_n$ gives $|t|\le B_n+2$. Hence $\mathcal P_n$ vanishes outside $E_n$. By \eqref{cond:digit-summability} and \eqref{eq:proof-cf}, $\sum_n q_nR_n<\infty$, so the separation of the centers by at least $\Delta_{n-1}$ gives disjoint $Q_{n,k}$ for large $n$.

To apply \eqref{eq:three-break-weighted}, we check the atom lengths and slopes used in Lemma~\ref{lem:three-break-weighted}. Use the atoms $\mathcal A_n$ defined as in Lemma~\ref{lem:three-break-weighted}. The marked indices at earlier active levels $j$ are bounded by $(B_j+2)q_j$, and $(B_j+2)q_j/q_{j+1}\le3B_j/k_{j+1}\to0$.
Since $q_{j+1}\le q_n$ for $j<n$ and the finitely many initial levels contribute only fixed indices, all marked indices are uniformly $o(q_n)$. Thus the absolute difference between the indices of any two distinct marked points is less than $q_n$ for all sufficiently large $n$. By \eqref{eq:best-approximation}, consecutive marked points are separated by at least $\Delta_{n-1}$, so every atom $I$ has $|I|\ge\Delta_{n-1}$.
The exponent slope bound is still $K_n$ from \eqref{eq:previous-corrections-slope}, with $K_n/q_n\to0$ by \eqref{cond:weighted-digit-summability}. Both inequalities in \eqref{eq:three-break-weighted} therefore hold for weights $f$ whose affine exponents have slopes of absolute value at most $2K_n$. The error sequence $(\eta_n)$ in the second inequality remains summable by \eqref{cond:weighted-digit-summability}, \eqref{eq:three-break-slope-sum}, and $|D_n|\le(\max_i|a_i|)B_n$.

We now use the proof of Lemma~\ref{lem:three-break-partial-integrals} for the partial sums of $\sum_n(\mathcal R_n+\mathcal P_n)$. Choose $n_0$ sufficiently large and define $S_j$ and $Z_j$ as in that lemma. The correction identities, $\sum_n\ell(E_n)<\infty$, and \eqref{eq:three-break-weighted} give a transfer function whose exponential is integrable exactly when $\sup_jZ_j<\infty$. The same criterion holds for every transfer function, since they differ by constants.

To estimate $Z_n-Z_{n-1}$, put
\[
P_n=\int_{S^1}e^{S_{n-1}+\mathcal R_n}(e^{\mathcal P_n}-1)_+\,d\ell .
\]
The argument in part (i) of Lemma~\ref{lem:three-break-increments} then gives
\begin{equation}
\label{eq:finite-break-increments}
|Z_n-Z_{n-1}-P_n|\le \xi_n Z_{n-1},\qquad
\xi_n=\eta_n+C_9C_5q_nR_n,\qquad \sum_{n\ge n_0}\xi_n<\infty,
\end{equation}
where $C_9=\exp(C_4\sup_j|D_j|)$. As in that lemma, $\inf_j Z_j>0$ and $\sup_j Z_j<\infty$ if and only if $\sum_nP_n<\infty$.

To estimate $P_n$, we first bound the integral of $(e^{\mathcal P_n}-1)_+$ on each $Q_{n,k}$ in terms of $\mathcal M_n$ from \eqref{eq:full-profile-mass}.
Put $A=\sum_{i=1}^{m-1}|a_i|$.

\begin{lemma}
\label{lem:finite-break-profile-mass}
For all sufficiently large $n$ with $B_n>0$ and every $1\le k\le q_n$,
\begin{equation}
\label{eq:finite-break-profile-two-sided}
\begin{aligned}
e^{-A}\Delta_n\bigl(\mathcal M_n-8(e^A-1)B_n\bigr)_+
&\le\int_{Q_{n,k}}(e^{\mathcal P_n}-1)_+\,d\ell\\
&\le e^A\Delta_n\bigl(\mathcal M_n+8(1-e^{-A})B_n\bigr).
\end{aligned}
\end{equation}

\end{lemma}

\begin{proof}
We first compute the value of $\mathcal P_n$ on the intervals of length $\Delta_n$ in $Q_{n,k}$. Set $M_{i,n}=0$ for every $i$ in \eqref{eq:finite-break-corrections} and denote the resulting function by $\mathcal P_n^{(0)}$. As in the proof of Lemma~\ref{lem:three-break-profile}, the intervals on the two sides of $k\rho$ are
\begin{equation}
\label{eq:finite-break-interval-partition}
k\rho+t\delta_n+J_n,\qquad
k\rho+(-1-t)\delta_n+J_n,
\qquad t=0,\ldots,4B_n-1.
\end{equation}

By \eqref{eq:profile-positive-digit} and the negative-digit calculation following it, we have, for $x\in Q_{n,k}$,
\[
\begin{aligned}
\sum_{j=0}^{d-1}\bigl(\mathsf C_{jq_n}\mathbf1_{J_n}\bigr)(x)
&=\sum_{t\ge0}(d-1-t)_+\,\mathbf1_{k\rho+t\delta_n+J_n}(x)
&&\text{if } b_{i,n}=d>0,\\
-\sum_{j=1}^{e}\bigl(\mathsf C_{-jq_n}\mathbf1_{J_n}\bigr)(x)
&=\sum_{t\ge0}(e-t)_+\,\mathbf1_{k\rho+(-1-t)\delta_n+J_n}(x)
&&\text{if } b_{i,n}=-e<0.
\end{aligned}
\]
If $b_{i,n}=0$, the signed sum is zero.

Multiplying the coefficients by $(-1)^{n+1}a_i$ and summing over $i$ gives, for the integer values of $t$ above,
\[
\mathcal P_n^{(0)}(x)=
\begin{cases}
(-1)^{n+1}\displaystyle\sum_{i=1}^{m-1}a_i(d_{i,n}^+-t)_+
 = V_n^+(t), & x\in k\rho+t\delta_n+J_n,\\[4pt]
(-1)^{n+1}\displaystyle\sum_{i=1}^{m-1}a_i(d_{i,n}^--t)_+
 = V_n^-(t), & x\in k\rho+(-1-t)\delta_n+J_n .
\end{cases}
\]

\par
There are $4B_n$ intervals on each side of $k\rho$ in \eqref{eq:finite-break-interval-partition}. Together they partition $Q_{n,k}$ up to endpoints, and each has length $\Delta_n$. Integrating over these intervals gives the finite sum below. Since $d_{i,n}^\pm\le B_n$, both $V_n^+(t)$ and $V_n^-(t)$ vanish for $t\ge B_n$, so extending the sum to all nonnegative integers gives $\mathcal M_n$ from \eqref{eq:full-profile-mass}.
\begin{equation}
\label{eq:finite-break-zero-prefix-integral}
\begin{aligned}
\int_{Q_{n,k}}(e^{\mathcal P_n^{(0)}}-1)_+\,d\ell
&=\Delta_n\sum_{t=0}^{4B_n-1}
\left((e^{V_n^+(t)}-1)_++(e^{V_n^-(t)}-1)_+\right)\\
&=\Delta_n\mathcal M_n.
\end{aligned}
\end{equation}

We now restore the indices $M_{i,n}$. The coefficient calculation for \eqref{eq:profile-digit-signed-sum} in Lemma~\ref{lem:three-break-profile} shows that, since $|M_{i,n}|<q_n$, for each digit $b_{i,n}$ the coefficient of any fixed interval in the partition of $Q_{n,k}$ changes by at most one. The multiplier of this signed sum in \eqref{eq:finite-break-corrections} is $(-1)^{n+1}a_i$, so the contribution of that digit to $\mathcal P_n-\mathcal P_n^{(0)}$ has absolute value at most $|a_i|$. Summing over $i$ yields
\begin{equation}
\label{eq:finite-break-coefficient-comparison}
|\mathcal P_n(x)-\mathcal P_n^{(0)}(x)|
\le \sum_{i=1}^{m-1}|a_i|=A
\end{equation}
for almost every $x\in Q_{n,k}$.
The support bounds and the inequality $|M_{i,n}|<q_n$ used in this comparison follow from \eqref{cond:digit-summability}, so \eqref{eq:finite-break-coefficient-comparison} also holds when \eqref{cond:jump-subsets} fails.

To pass from \eqref{eq:finite-break-zero-prefix-integral} to the integral involving $\mathcal P_n$, note that $|v-w|\le A$ gives
\[
e^{-A}(e^w-1)_+-(1-e^{-A})
\le (e^v-1)_+
\le e^A(e^w-1)_++(e^A-1).
\]
Indeed, monotonicity bounds $(e^v-1)_+$ between $(e^{w-A}-1)_+$ and $(e^{w+A}-1)_+$. For $w\ge0$, the stated bounds follow by expanding $e^{w\pm A}-1$. For $w<0$, the left-hand side is nonpositive and $(e^v-1)_+\le e^A-1$.

Apply these inequalities with $v=\mathcal P_n(x)$ and $w=\mathcal P_n^{(0)}(x)$ using \eqref{eq:finite-break-coefficient-comparison}. Each additive error is integrated over an interval of length $\ell(Q_{n,k})=8B_n\Delta_n$. By \eqref{eq:finite-break-zero-prefix-integral},
\[
\begin{aligned}
\int_{Q_{n,k}}(e^{\mathcal P_n}-1)_+\,d\ell
&\ge e^{-A}\Delta_n\mathcal M_n-8(1-e^{-A})B_n\Delta_n,\\
\int_{Q_{n,k}}(e^{\mathcal P_n}-1)_+\,d\ell
&\le e^A\Delta_n\mathcal M_n+8(e^A-1)B_n\Delta_n .
\end{aligned}
\]
The integral is nonnegative, so taking the positive part in the first bound gives \eqref{eq:finite-break-profile-two-sided}.

\end{proof}

We use the bounds in \eqref{eq:finite-break-profile-two-sided} to estimate $P_n$. Put
\[
\lambda_n=q_n\Delta_n\mathcal M_n,
\qquad
\beta_n=q_n\Delta_n B_n.
\]
The continued-fraction bounds in \eqref{eq:proof-cf} and \eqref{cond:digit-summability} give $\sum_n\beta_n<\infty$.

\begin{lemma}
\label{lem:finite-break-Pn}
There is a constant $C_{13}>0$ depending only on the log jumps and $\sup_j|D_j|$ such that, for all sufficiently large $n$,
\begin{equation}
\label{eq:finite-break-mass-increment-upper}
P_n\le C_{13}(\lambda_n+\beta_n)Z_{n-1}.
\end{equation}
Fix an integer $N\ge26$. There is a constant $c_3>0$ depending only on $N$, the log jumps, and $\sup_j|D_j|$ such that, for all sufficiently large $n$,
\begin{equation}
\label{eq:finite-break-mass-increment-lower}
P_n\ge c_3\bigl(\lambda_n-8(e^A-1)\beta_n\bigr)_+ Z_{n-N-1}.
\end{equation}

\end{lemma}

\begin{proof}
To prove \eqref{eq:finite-break-mass-increment-upper}, take $n$ sufficiently large. If $B_n=0$, then $\mathcal P_n=0$ and both sides vanish. Suppose $B_n>0$. A grid interval $J$ of length $1/q_n$ meets at most six of the $Q_{n,k}$, as in Lemma~\ref{lem:three-break-increments}. Since $\mathcal P_n$ vanishes outside $E_n$, summing the upper bound in \eqref{eq:finite-break-profile-two-sided} over those $Q_{n,k}$ gives
\[
\int_J(e^{\mathcal P_n}-1)_+\,d\ell
\le 6e^A\Delta_n\bigl(\mathcal M_n+8(1-e^{-A})B_n\bigr).
\]

Put $f=e^{S_{n-1}}$ on an atom $I$ of $\mathcal A_n$. We apply the calculation in part (ii) of Lemma~\ref{lem:three-break-increments} to the preceding bound on each grid interval $J$. Full intervals use $\sup_J f\le e q_n\int_J f\,d\ell$, and each of the at most two partial intervals uses $\sup_I f\le2e^{1/2}q_n\int_I f\,d\ell$ by \eqref{eq:three-break-atom-weight-lower}. Consequently,
\[
\int_I f(e^{\mathcal P_n}-1)_+\,d\ell
\le 6e^A(e+4e^{1/2})\max\{1,8(1-e^{-A})\}(\lambda_n+\beta_n)\int_I f\,d\ell .
\]
Finally, $e^{\mathcal R_n}\le C_9$ and $\sum_{I\in\mathcal A_n}\int_I f\,d\ell=Z_{n-1}$. Applying these bounds to the definition of $P_n$ gives \eqref{eq:finite-break-mass-increment-upper} with $C_{13}=6C_9e^A(e+4e^{1/2})\max\{1,8(1-e^{-A})\}$.

To prove \eqref{eq:finite-break-mass-increment-lower}, fix $N\ge26$ and take $n$ sufficiently large. As above, the bound holds if $B_n=0$, so suppose $B_n>0$. On each atom $I$ of $\mathcal A_{n-N}$, let $f=e^{S_{n-N-1}}$ and take $J\subset I$ of length $d$ as in the proof of Lemma~\ref{lem:three-break-increment-lower}. Then $f\ge e^{-1}\sup_I f$ on $J$ and $\int_I f\,d\ell\le d\sup_I f$.

The support and atom bounds verified above allow us to use Claim~1 in that proof. It gives at least $\tfrac12 q_nd$ disjoint intervals $Q_{n,k}\subset J$ on which $\mathcal P_j=0$ for $n-N\le j<n$. On each of them,
\[
e^{S_{n-1}+\mathcal R_n}
=f\exp\left(\sum_{j=n-N}^{n}\mathcal R_j\right)
\ge e^{-1}C_9^{-(N+1)}\sup_I f,
\]
since $e^{\mathcal R_j}\ge C_9^{-1}$. Combining this lower bound with the lower bound in \eqref{eq:finite-break-profile-two-sided} and the count from Claim~1 gives
\[
\begin{aligned}
\int_I e^{S_{n-1}+\mathcal R_n}(e^{\mathcal P_n}-1)_+\,d\ell
&\ge \tfrac12 q_nd\,
   \bigl(e^{-1}C_9^{-(N+1)}\sup_I f\bigr)
   \bigl(e^{-A}\Delta_n(\mathcal M_n-8(e^A-1)B_n)_+\bigr)\\
&=c_3(\lambda_n-8(e^A-1)\beta_n)_+ d\sup_I f
\ge c_3(\lambda_n-8(e^A-1)\beta_n)_+\int_I f\,d\ell ,
\end{aligned}
\]
where $c_3=\tfrac12 e^{-A-1}C_9^{-(N+1)}$. Summing over $I\in\mathcal A_{n-N}$ gives \eqref{eq:finite-break-mass-increment-lower}.

\end{proof}

\begin{proof}[Proof of Lemma~\ref{lem:finite-break-integrability}]
The preceding construction gives a transfer function. Its exponential is integrable if and only if $(Z_n)$ is bounded. Since any two transfer functions differ by a constant almost everywhere, it suffices to show that $(Z_n)$ is bounded exactly when \eqref{cond:full-profile} holds.

By \eqref{eq:proof-cf} and the definition $\lambda_n=q_n\Delta_n\mathcal M_n$, we have
\[
\frac{\mathcal M_n}{3k_{n+1}}\le\lambda_n\le\frac{\mathcal M_n}{k_{n+1}}
\qquad(n\ge1).
\]
Thus \eqref{cond:full-profile} is equivalent to $\sum_n\lambda_n<\infty$.

Suppose first that \eqref{cond:full-profile} holds. By \eqref{eq:finite-break-increments} and the upper bound \eqref{eq:finite-break-mass-increment-upper},
\[
Z_n\le \bigl(1+\xi_n+C_{13}(\lambda_n+\beta_n)\bigr) Z_{n-1}
\]
for all sufficiently large $n$. The series $\sum_n\xi_n$ and $\sum_n\beta_n$ converge by \eqref{eq:finite-break-increments} and \eqref{cond:digit-summability}, respectively. Since $\sum_n\lambda_n<\infty$, iterating the inequality gives a uniform bound on $Z_n$.

Conversely, suppose that $(Z_n)$ is bounded. Then \eqref{eq:finite-break-increments} gives $\sum_nP_n<\infty$, and the positive lower bound established above gives $z_*:=\inf_{j\ge n_0-1}Z_j>0$. Fix $N\ge26$. For all sufficiently large $n$, the lower bound \eqref{eq:finite-break-mass-increment-lower} gives
\[
P_n\ge c_3 z_*\bigl(\lambda_n-8(e^A-1)\beta_n\bigr)_+ .
\]
Hence $\sum_n(\lambda_n-8(e^A-1)\beta_n)_+<\infty$. Now
\[
\lambda_n\le\bigl(\lambda_n-8(e^A-1)\beta_n\bigr)_+
             +8(e^A-1)\beta_n .
\]
Both series on the right converge, so $\sum_n\lambda_n<\infty$. This gives \eqref{cond:full-profile}.
\end{proof}

\begin{proof}[Proof of Lemma~\ref{lem:full-profile-height}]
Both graphs in Figure~\ref{fig:profile-geometry} have the same maximum $H$. If the plateau in the graph on the right contains $L$ integer arguments, it contributes $L(e^H-1)$ to the sum defining $\mathcal M_n$. Under \eqref{cond:jump-subsets}, any affine piece that takes positive values has a slope bounded away from zero in absolute value. Along the integer arguments of each such piece, the exponentials decrease geometrically when read in order of decreasing value. We use this estimate to compare $\mathcal M_n$ with $e^{H_n}-1$.

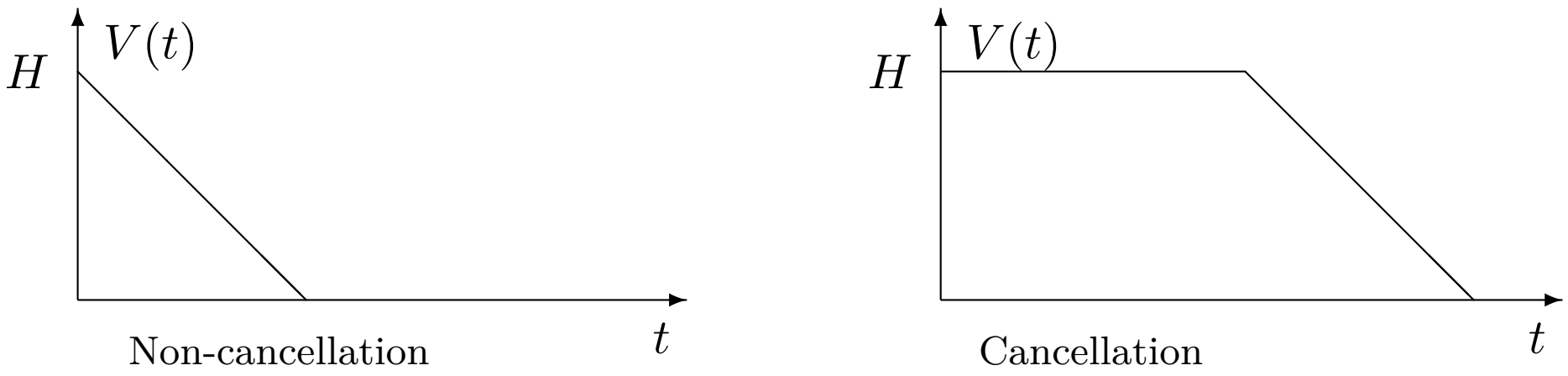
\begin{figure}[!htbp]
\centering
\setlength{\unitlength}{1mm}
\begin{picture}(126,31)
\put(5,5){\vector(1,0){48}}
\put(5,5){\vector(0,1){23}}
\put(7,25){\makebox(0,0)[l]{$V(t)$}}
\put(51,2){\makebox(0,0){$t$}}
\put(1,23){\makebox(0,0){$H$}}
\put(5,23){\line(1,-1){18}}
\put(9,1){\makebox(0,0)[l]{\footnotesize Non-cancellation}}
\put(73,5){\vector(1,0){49}}
\put(73,5){\vector(0,1){23}}
\put(75,25){\makebox(0,0)[l]{$V(t)$}}
\put(120,2){\makebox(0,0){$t$}}
\put(69,23){\makebox(0,0){$H$}}
\put(73,23){\line(1,0){24}}
\put(97,23){\line(1,-1){18}}
\put(76,1){\makebox(0,0)[l]{\footnotesize Cancellation}}
\end{picture}
\caption[Two profiles with the same maximum]{Two profiles with the same maximum $H$. The positive plateau on the right can contribute many terms of size $e^H-1$ to the sum in \eqref{eq:full-profile-mass}.}
\label{fig:profile-geometry}
\end{figure}

We compare the sum in \eqref{eq:full-profile-mass} with its largest term. By \eqref{eq:finite-break-height}, if $H_n>0$, then one of $V_n^+$ and $V_n^-$ attains $H_n$ at $t=0$ or at one of the integers $d_{i,n}^\pm$. Hence $e^{H_n}-1\le\mathcal M_n$. This inequality also holds when $H_n=0$.

For the upper bound, fix one sign and write the distinct positive values of $d_{i,n}^\pm$ as $0<t_1<\cdots<t_L$, with $t_0=0$. If there are no positive values, then $V_n^\pm$ is identically zero. Otherwise, $V_n^\pm(t)$ vanishes for $t\ge t_L$, and for $t\in[t_{r-1},t_r)$ we have
\[
V_n^\pm(t)=(-1)^{n+1}\sum_{i\in J_r}a_i(d_{i,n}^\pm-t),
\qquad
J_r=\{1\le i<m:d_{i,n}^\pm\ge t_r\}.
\]
Indeed, on that interval $d_{i,n}^\pm>t$ exactly when $i\in J_r$. The slope as a function of $t$ is $\tau_r=(-1)^n\sum_{i\in J_r}a_i$. Each $J_r$ is nonempty and omits $0$, so \eqref{cond:jump-subsets} gives
\[
|\tau_r|\ge\gamma,\qquad
\gamma=\min_{\varnothing\ne J\subsetneq\{0,\ldots,m-1\}}
\left|\sum_{i\in J}a_i\right|>0.
\]

On any such interval with a positive value at an integer argument, start at an integer where $V_n^\pm$ is largest on that interval and move one integer at a time toward smaller values. Each step decreases $V_n^\pm$ by $|\tau_r|$. As long as the values stay positive, their exponentials form a geometric progression with first term at most $e^{H_n}$ and ratio at most $e^{-\gamma}$. Since $(e^v-1)_+\le e^v$ for $v>0$, we obtain
\[
\sum_{t\in[t_{r-1},t_r)\cap\mathbb Z}
(e^{V_n^\pm(t)}-1)_+
\le e^{H_n}\sum_{\nu\ge0}e^{-\nu\gamma}
=\frac{e^{H_n}}{1-e^{-\gamma}}.
\]
There are at most $m-1$ intervals for each sign. Set $C_{14}=2(m-1)/(1-e^{-\gamma})$. If $B_n>0$, then $B_n\ge1$, so $e^{H_n}\le e^{H_n}-1+B_n$. If $B_n=0$, then $H_n=\mathcal M_n=0$. Combining the bounds gives
\begin{equation}
\label{eq:full-profile-height-comparison}
e^{H_n}-1\le\mathcal M_n
\le C_{14}\bigl(e^{H_n}-1+B_n\bigr).
\end{equation}

Divide \eqref{eq:full-profile-height-comparison} by $k_{n+1}$ and sum over $n$. The lower bound gives \eqref{cond:finite-break-exponential} whenever \eqref{cond:full-profile} holds. Conversely, if \eqref{cond:finite-break-exponential} holds, the series on the right converges because $\sum_n B_n/k_{n+1}<\infty$ by \eqref{cond:digit-summability}. This gives \eqref{cond:full-profile}.
\end{proof}

\section{Examples}
\label{sec:examples}

The three maps in this section have four breaks and fail \eqref{cond:jump-subsets}.

Teplinsky's example satisfies \eqref{cond:digit-summability}, \eqref{cond:weighted-digit-summability}, and \eqref{cond:full-profile}, and its invariant measure is absolutely continuous. The second example has an absolutely continuous invariant measure although \eqref{cond:digit-summability} fails. The third example satisfies \eqref{cond:digit-summability}, \eqref{cond:weighted-digit-summability}, and \eqref{cond:finite-break-exponential}, but \eqref{cond:full-profile} fails and the invariant measure is singular.

\subsection[Teplinsky's example]{Teplinsky's example}
The PL circle homeomorphism $T$ in \cite[Theorem~1]{teplinsky} has four breaks on distinct orbits and an absolutely continuous invariant measure. Its successive jump ratios are $a^{-1},a,a,a^{-1}$, where $a>1$, so \eqref{cond:jump-subsets} fails.

We compute the rotation coordinates of the breaks to apply Theorem~\ref{thm:full-profile}.

Write $\eta_{2j}$ for the geometric lengths denoted by $\delta_{2j}$ in \cite[Section~2]{teplinsky}, and keep $\delta_n=q_n\rho-p_n$ for the rotation errors. For $j\ge0$, put $x_j=\eta_{2j}$ and $y_j=\eta_{2j}+a\eta_{2j+2}$. The break points of $T$ are
\[
0,\qquad x_0,\qquad T(x_1),\qquad T(y_0).
\]

For $j\ge1$, write $f_j$ and $g_j$ for the return maps given by the restrictions of $T^{q_j}$ and $T^{q_{j-1}}$ in the local coordinate at $0$ \cite[Section~3.1]{teplinsky}.
For $n\ge1$, the return maps satisfy the following relation \cite[Section~3.2]{teplinsky}:
\begin{equation}
\label{eq:teplinsky-return}
f_{2n}=f_{2n-1}^{\,k_{2n}}\circ g_{2n-1}.
\end{equation}
In the composition \eqref{eq:teplinsky-return}, the interval $(x_{n-1},y_{n-1})$, where $f_{2n-1}$ has slope $a^{-1}$, is reached on the last application of $f_{2n-1}$. Before that application, $g_{2n-1}$ accounts for $q_{2n-2}$ iterates of $T$ and each of the first $k_{2n}-1$ applications of $f_{2n-1}$ accounts for $q_{2n-1}$. The total number of iterates before the last application is
\[
q_{2n-2}+(k_{2n}-1)q_{2n-1}=q_{2n}-q_{2n-1}.
\]

The preimages of $x_{n-1}$ and $y_{n-1}$ under $T^{q_{2n}-q_{2n-1}}$ bound the interval where $f_{2n}$ has slope $a^{-1}$. Let $d_{2n-1}$ be the length of the positively oriented return interval from $T^{q_{2n-1}}(0)$ to $0$. In the domain of $f_{2n}$ these two points are \cite[Proposition~1]{teplinsky}
\[
\begin{aligned}
g_{2n}(x_{n+1})&=-d_{2n-1}+a\eta_{2n+2},\\
g_{2n}(y_n)&=-d_{2n-1}+a\eta_{2n+2}+a\eta_{2n}.
\end{aligned}
\]
These expressions follow from $g_{2n}(0)=-d_{2n-1}$ and the slopes $a$ up to $x_n=\eta_{2n}$ and $1$ thereafter. Since $g_{2n}$ represents $T^{q_{2n-1}}$, the number of iterates from $x_{n+1}$ to $x_{n-1}$ and from $y_n$ to $y_{n-1}$ is $(q_{2n}-q_{2n-1})+q_{2n-1}=q_{2n}$. Hence
\[
T^{q_{2n}}(x_{n+1})=x_{n-1},\qquad
T^{q_{2n}}(y_n)=y_{n-1}.
\]

Let $\phi=h^{-1}$ with $\phi(0)=0$. Applying $\phi$ to these two identities and using $q_{2n}\rho\equiv\delta_{2n}\pmod 1$ gives
\[
\phi(x_{n-1})\equiv\phi(x_{n+1})+\delta_{2n},\qquad
\phi(y_{n-1})\equiv\phi(y_n)+\delta_{2n}\pmod 1.
\]

Iterate the first congruence over odd $n$ for $x_0$ and even $n$ for $x_1$, and the second over all $n\ge1$ for $y_0$. Since $x_j,y_j\to0$ and $\phi(0)=0$, this gives
\[
\begin{aligned}
\phi(x_0)&\equiv U:=\sum_{j\ge0}\delta_{4j+2},\\
\phi(x_1)&\equiv V:=\sum_{j\ge0}\delta_{4j+4},\\
\phi(y_0)&\equiv \sum_{n\ge1}\delta_{2n}=U+V
\end{aligned}
\qquad\pmod 1.
\]
Finally, $\phi(Tx)\equiv\phi(x)+\rho\pmod 1$, so the four break coordinates are
\[
(u_0,u_1,u_2,u_3)\equiv(0,U,\rho+V,\rho+U+V)\pmod 1.
\]

The series for $U$, $V$, and $\rho=\delta_0$ have disjoint supports in the digit index. The resulting expansions of $u_1,u_2,u_3$ have only digits $0$ and $1$, with $b_{3,n}=b_{1,n}+b_{2,n}$. The continued-fraction coefficients in the construction satisfy $\sum_n 1/k_{n+1}<\infty$ \cite[Section~2]{teplinsky}. Since $\sum_{i=1}^3|b_{i,n}|\le3$, the digits satisfy \eqref{cond:digit-summability}. The log jumps give $D_n=(\log a)(b_{1,n}+b_{2,n}-b_{3,n})=0$, which proves \eqref{cond:weighted-digit-summability}.

For digits $0$ and $1$, we have $d_{i,n}^+=d_{i,n}^-=0$. Thus $V_n^+(t)=V_n^-(t)=0$ for every $t\ge0$, so $\mathcal M_n=0$ for every $n$. Condition \eqref{cond:full-profile} holds, and Theorem~\ref{thm:full-profile} gives $\mu\sim\ell$.

\subsection[Absolute continuity without (B)]{Absolute continuity without \eqref{cond:digit-summability}}
Take $\rho=\sqrt 2-1$, whose continued-fraction coefficients are all $2$. Let $h$ be a PL circle homeomorphism fixing $0$ with slopes $1+\eta$ on $[0,1/2)$ and $1-\eta$ on $[1/2,1)$, where $0<\eta<1$. The map $T=h\circ R_\rho\circ h^{-1}$ has invariant measure $h_\#\ell\sim\ell$, since $h$ and $h^{-1}$ are Lipschitz.

To locate the breaks of $T$, differentiate $T(h(x))=h(x+\rho)$ at points where both sides are differentiable. This gives
\[
DT(h(x))=\frac{Dh(x+\rho)}{Dh(x)}.
\]

The denominator can change at $x\in\{0,1/2\}$, and the numerator can change at $x\in\{-\rho,1/2-\rho\}$ modulo one. Since $0<\rho<1/2$, the four possible break coordinates, in increasing order, are
\[
(u_0,u_1,u_2,u_3)=(0,1/2-\rho,1/2,1-\rho).
\]
Putting $c=(1+\eta)/(1-\eta)>1$, we obtain
\[
DT(h(x))=
\begin{cases}
1, & 0<x<1/2-\rho,\\
c^{-1}, & 1/2-\rho<x<1/2,\\
1, & 1/2<x<1-\rho,\\
c, & 1-\rho<x<1.
\end{cases}
\]
The slopes change across each of the four points, including across $0$ on the circle. Thus $h(u_0),h(u_1),h(u_2),h(u_3)$ are exactly the breaks of $T$. With $a=\log c$, the jumps of $g=\log DT\circ h$ are $a,a,-a,-a$ in this order. A pair with log jumps $a$ and $-a$ has product of jump ratios equal to one, so \eqref{cond:jump-subsets} fails.

Since $k_{n+1}=2$ for every $n$, condition \eqref{cond:digit-summability} requires an expansion with only finitely many nonzero digits. By $\delta_n=q_n\rho-p_n$, any finite sum of integer multiples of $\delta_n$ lies in $G_\rho$. But $1/2\notin G_\rho$, since $\rho$ is irrational. Therefore the break coordinate $u_2=1/2$ has no expansion satisfying \eqref{cond:digit-summability}.

For the expansions below, $D_n=0$ for every $n$ and $H_n=0$ for $n\ge1$. Since $\delta_n=(-1)^n\rho^{n+1}$, we have
\[
\sum_{j\ge0}\delta_{2j}=\frac{\rho}{1-\rho^2}=\frac12.
\]
Use this sum for $u_2=1/2$, subtract $\delta_0=\rho$ for $u_1=1/2-\rho$, and take $-\delta_0$ for $u_3=1-\rho$ modulo one. The digits are
\[
(b_{1,n},b_{2,n},b_{3,n})=
\begin{cases}
(0,1,-1), & n=0,\\
(1,1,0), & n>0 \text{ even},\\
(0,0,0), & n \text{ odd}.
\end{cases}
\]
Thus $D_n=a(b_{1,n}-b_{2,n}-b_{3,n})=0$ for every $n$. For $n\ge1$, all digits are $0$ or $1$, so $d_{i,n}^+=d_{i,n}^-=0$ and $H_n=0$. Hence the series in \eqref{cond:weighted-digit-summability} and \eqref{cond:finite-break-exponential} converge for these expansions.
The same digits give $\mathcal M_n=0$ for $n\ge1$, so the series in \eqref{cond:full-profile} also converges for these expansions.

\subsection[Singularity when (M) fails]{Singularity when \eqref{cond:full-profile} fails}

We choose the digits so that, at each odd level $n=2j-1$, $V_n^+$ takes its maximum value $j$ at $j^2$ consecutive integer arguments.

The value $j$ determines the contribution to \eqref{cond:finite-break-exponential}, while its $j^2$ repetitions give a lower bound for $\mathcal M_{2j-1}$.
Take $(a_0,a_1,a_2,a_3)=(-1,1,-1,1)$. For $j\ge1$, put $k_{2j-1}=2$, $k_{2j}=\lceil j^2e^j\rceil$, and set
\[
(b_{1,2j-1},b_{2,2j-1},b_{3,2j-1})=(j^2+j,j^2,-j),\qquad
b_{i,2j}=0\quad(j\ge0,\ 1\le i\le3).
\]
Define the coordinates by \eqref{eq:ostrowski-expansion}, with $u_0=0$. The digits satisfy \eqref{cond:digit-summability} because
\[
\sum_{n\ge0}\frac{B_n}{k_{n+1}}
=\sum_{j\ge1}\frac{2j^2+2j}{k_{2j}}
\le\sum_{j\ge1}(2+2/j)e^{-j}<\infty .
\]
At the odd levels, $D_{2j-1}=(j^2+j)-j^2-j=0$. At the even levels all digits vanish. Thus \eqref{cond:weighted-digit-summability} holds. The four digit sequences differ pairwise at infinitely many indices, so the coordinates are distinct by Lemma~\ref{lem:digit-tails}. We can relabel the nonzero coordinates in cyclic order together with their jumps.

At level $n=2j-1$, the sign factor $(-1)^{n+1}$ in \eqref{eq:finite-break-profiles} is $1$. The two positive digits and the single negative digit give
\[
V_n^+(t)=(j^2+j-1-t)_+-(j^2-1-t)_+,
\qquad
V_n^-(t)=(j-t)_+ .
\]
On $0\le t\le j^2-1$,
\[
V_n^+(t)=(j^2+j-1-t)-(j^2-1-t)=j.
\]
For $t\ge j^2-1$, $V_n^+(t)=(j^2+j-1-t)_+\le j$, and $V_n^-(t)\le j$ for every $t\ge0$. Thus $H_{2j-1}=j$. At the even levels all digits vanish, so $H_{2j}=0$. This gives \eqref{cond:finite-break-exponential}, since
\[
\sum_{n\ge0}\frac{e^{H_n}-1}{k_{n+1}}
=\sum_{j\ge1}\frac{e^j-1}{k_{2j}}\le\sum_{j\ge1}\frac1{j^2}<\infty .
\]

To realize these data by a PL map, take the zero-mean step function $g$ with the prescribed jumps at $u_i$. The conformal measure theorem for irrational rotations gives an atomless probability $\nu$ with full support satisfying $\nu(R_\rho E)=\int_E e^g\,d\nu$ for Borel sets $E$ \cite[\S1, theorem following Proposition~1.1]{anss}. Its distribution function $h$ conjugates $R_\rho$ to a PL map $T=h\circ R_\rho\circ h^{-1}$. Indeed, on every interval on which $g$ is constant the conformal identity gives slope $e^g$ on its image under $h$. Thus the breaks are exactly $h(u_i)$ with the prescribed jumps, and \eqref{cond:jump-subsets} fails.

Each of the $j^2$ integer arguments $t=0,\ldots,j^2-1$ contributes $e^j-1$ to \eqref{eq:full-profile-mass} at level $2j-1$. Hence
\[
\mathcal M_{2j-1}\ge j^2(e^j-1),
\qquad
\sum_{n\ge0}\frac{\mathcal M_n}{k_{n+1}}
\ge\sum_{j\ge1}\frac{j^2(e^j-1)}{\lceil j^2e^j\rceil}
=\infty,
\]
since the summands on the right tend to $1$. Thus \eqref{cond:full-profile} fails. As the expansions satisfy \eqref{cond:digit-summability} and \eqref{cond:weighted-digit-summability}, Theorem~\ref{thm:full-profile} gives $\mu\perp\ell$.

\section*{Declaration of AI use}
OpenAI's ChatGPT and Codex were used to assist with drafting some of the proofs, improving the language of the manuscript, and preparing the \LaTeX{} source. The AI-assisted material was carefully checked and revised by the authors. The authors take full responsibility for the content of this article.


\begin{thebibliography}{10}

\bibitem{herman}
M. R. Herman, \emph{Sur la conjugaison diff\'erentiable des diff\'eomorphismes du cercle \`a des rotations},
Publ. Math. IH\'ES \textbf{49} (1979), 5--233.
\href{https://www.numdam.org/item/PMIHES_1979__49__5_0/}{Numdam}.

\bibitem{dmla}
A. Dzhalilov, D. Mayer, S. Djalilov, and A. Aliyev,
\emph{An Extention of Herman's Theorem for Nonlinear Circle Maps with Two Breaks},
Russ. J. Nonlinear Dyn. \textbf{14} (2018), no.~4, 553--577.
\href{https://doi.org/10.20537/nd180409}{DOI}.

\bibitem{am}
A. Adouani and H. Marzougui,
\emph{Singular measures for class \(P\)-circle homeomorphisms with several break points},
Ergodic Theory Dynam. Systems \textbf{34} (2014), 423--456.
\href{https://www.cambridge.org/core/journals/ergodic-theory-and-dynamical-systems/article/abs/singular-measures-for-class-pcircle-homeomorphisms-with-several-break-points/28822ED28416DCB9AA8667BD8AFFC58C}{Publisher}.

\bibitem{akhadkulov-dzhalilov-mayer}
H. Akhadkulov, A. Dzhalilov, and D. Mayer,
\emph{On conjugations of circle homeomorphisms with two break points},
Ergodic Theory Dynam. Systems \textbf{34} (2014), 725--741.
\href{https://doi.org/10.1017/etds.2012.159}{DOI}.

\bibitem{teplinsky}
A. Teplinsky,
\emph{A circle diffeomorphism with breaks that is absolutely continuously linearizable},
Ergodic Theory Dynam. Systems \textbf{38} (2018), 371--383.
\href{https://doi.org/10.1017/etds.2016.24}{DOI}.

\bibitem{gp}
M. Guenais and F. Parreau,
\emph{Valeurs propres de transformations li\'ees aux rotations irrationnelles et aux fonctions en escalier},
arXiv preprint, 2006.
\href{https://arxiv.org/abs/math/0605250}{arXiv:math/0605250}.

\bibitem{ms}
C. C. Moore and K. Schmidt,
\emph{Coboundaries and homomorphisms for non-singular actions and a problem of H. Helson},
Proc. Lond. Math. Soc. (3) \textbf{40} (1980), 443--475.
\href{https://doi.org/10.1112/plms/s3-40.3.443}{DOI}.

\bibitem{yoccoz}
J.-C. Yoccoz,
\emph{Conjugaison diff\'erentiable des diff\'eomorphismes du cercle dont le nombre de rotation v\'erifie une condition diophantienne},
Ann. Sci. \'Ec. Norm. Sup\'er. (4) \textbf{17} (1984), no.~3, 333--359.
\href{https://www.numdam.org/item/ASENS_1984_4_17_3_333_0/}{Numdam}.

\bibitem{dk}
A. A. Dzhalilov and K. M. Khanin,
\emph{On an Invariant Measure for Homeomorphisms of a Circle with a Point of Break},
Funct. Anal. Appl. \textbf{32} (1998), no.~3, 153--161.
\href{https://doi.org/10.1007/BF02463336}{DOI}.

\bibitem{cfs}
I. P. Cornfeld, S. V. Fomin, and Ya. G. Sinai, \emph{Ergodic Theory},
Grundlehren Math. Wiss., vol.~245, Springer, New York, 1982.

\bibitem{katok-hasselblatt}
A. Katok and B. Hasselblatt, \emph{Introduction to the Modern Theory of Dynamical Systems},
Encyclopedia Math. Appl., vol.~54, Cambridge University Press, 1995.

\bibitem{denjoy}
A. Denjoy, \emph{Sur les courbes d\'efinies par les \'equations diff\'erentielles \`a la surface du tore},
J. Math. Pures Appl. (9) \textbf{11} (1932), 333--375.
\href{https://www.numdam.org/item/JMPA_1932_9_11__333_0/}{Numdam}.

\bibitem{yoccoz-denjoy}
J.-C. Yoccoz, \emph{Il n'y a pas de contre-exemple de Denjoy analytique},
C. R. Acad. Sci. Paris S\'er. I Math. \textbf{298} (1984), no.~7, 141--144.

\bibitem{arnold}
V. I. Arnol'd, \emph{Small denominators. I. Mapping the circle onto itself},
Izv. Akad. Nauk SSSR Ser. Mat. \textbf{25} (1961), no.~1, 21--86.

\bibitem{sinai-khanin}
Ya. G. Sinai and K. M. Khanin, \emph{Smoothness of conjugacies of diffeomorphisms of the circle with rotations},
Russian Math. Surveys \textbf{44} (1989), no.~1, 69--99.

\bibitem{ko-diff}
Y. Katznelson and D. Ornstein, \emph{The differentiability of the conjugation of certain diffeomorphisms of the circle},
Ergodic Theory Dynam. Systems \textbf{9} (1989), 643--680.
\href{https://doi.org/10.1017/S0143385700005277}{DOI}.

\bibitem{khanin-teplinsky-2009}
K. Khanin and A. Teplinsky, \emph{Herman's theory revisited},
Invent. Math. \textbf{178} (2009), 333--344.

\bibitem{ko-ac}
Y. Katznelson and D. Ornstein, \emph{The absolute continuity of the conjugation of certain diffeomorphisms of the circle},
Ergodic Theory Dynam. Systems \textbf{9} (1989), 681--690.
\href{https://doi.org/10.1017/S0143385700005289}{DOI}.

\bibitem{hawkins-schmidt}
J. Hawkins and K. Schmidt, \emph{On \(C^2\)-diffeomorphisms of the circle which are of type \(\mathrm{III}_1\)},
Invent. Math. \textbf{66} (1982), 511--518.

\bibitem{coelho-lopes-rocha}
Z. Coelho, A. Lopes, and L. F. da Rocha,
\emph{Absolutely continuous invariant measures for a class of affine interval exchange maps},
Proc. Amer. Math. Soc. \textbf{123} (1995), 3533--3542.

\bibitem{liousse-2004}
I. Liousse, \emph{PL homeomorphisms of the circle which are piecewise \(C^1\) conjugate to irrational rotations},
Bull. Braz. Math. Soc. (N.S.) \textbf{35} (2004), 269--280.

\bibitem{liousse-2005}
I. Liousse, \emph{Nombre de rotation, mesures invariantes et ratio set des hom\'eomorphismes affines par morceaux du cercle},
Ann. Inst. Fourier (Grenoble) \textbf{55} (2005), 431--482.

\bibitem{nakada}
H. Nakada, \emph{Piecewise linear homeomorphisms of type III and the ergodicity of cylinder flows},
Keio Math. Sem. Rep., no.~7 (1982), 29--40.
MR~0667804.

\bibitem{dlm-singular}
A. Dzhalilov, I. Liousse, and D. Mayer, \emph{Singular measures of piecewise smooth circle homeomorphisms with two break points},
Discrete Contin. Dyn. Syst. \textbf{24} (2009), 381--403.
\href{https://doi.org/10.3934/dcds.2009.24.381}{DOI}.

\bibitem{dms-several}
A. A. Dzhalilov, D. Mayer, and U. A. Safarov,
\emph{Piecewise-smooth circle homeomorphisms with several break points},
Izv. Math. \textbf{76} (2012), 94--112.
\href{https://doi.org/10.1070/IM2012v076n01ABEH002576}{DOI}.

\bibitem{adouani-conjugation}
A. Adouani, \emph{Conjugation between circle maps with several break points},
Ergodic Theory Dynam. Systems \textbf{36} (2016), 2351--2383.
\href{https://doi.org/10.1017/etds.2015.32}{DOI}.

\bibitem{dl-two}
A. A. Dzhalilov and I. Liousse, \emph{Circle homeomorphisms with two break points},
Nonlinearity \textbf{19} (2006), 1951--1968.
\href{https://doi.org/10.1088/0951-7715/19/8/010}{DOI}.

\bibitem{dzhalilov-1999}
A. A. Dzhalilov, \emph{Piecewise smoothness of conjugate homeomorphisms of a circle with corners},
Theoret. and Math. Phys. \textbf{120} (1999), 961--972.

\bibitem{khanin-teplinsky-2013}
K. Khanin and A. Teplinsky, \emph{Renormalization horseshoe and rigidity for circle diffeomorphisms with breaks},
Comm. Math. Phys. \textbf{320} (2013), 347--377.

\bibitem{cunha-smania}
K. Cunha and D. Smania, \emph{Rigidity for piecewise smooth homeomorphisms on the circle},
Adv. Math. \textbf{250} (2014), 193--226.

\bibitem{dms-conjugation}
A. Dzhalilov, D. Mayer, and U. Safarov,
\emph{On the conjugation of piecewise smooth circle homeomorphisms with a finite number of break points},
Nonlinearity \textbf{28} (2015), no.~7, 2441--2459.
\href{https://doi.org/10.1088/0951-7715/28/7/2441}{DOI}.

\bibitem{ostrowski}
A. Ostrowski, \emph{Bemerkungen zur Theorie der Diophantischen Approximationen},
Abh. Math. Sem. Univ. Hamburg \textbf{1} (1922), 77--98.
\href{https://doi.org/10.1007/BF02940581}{DOI}.

\bibitem{anss}
J. Aaronson, H. Nakada, O. Sarig, and R. Solomyak,
\emph{Invariant measures and asymptotics for some skew products},
Israel J. Math. \textbf{128} (2002), 93--134.
\href{https://doi.org/10.1007/BF02785420}{DOI}.

\bibitem{hardy-wright}
G. H. Hardy and E. M. Wright, \emph{An Introduction to the Theory of Numbers},
6th ed., revised by D. R. Heath-Brown and J. H. Silverman, Oxford University Press, Oxford, 2008.
\href{https://doi.org/10.1093/oso/9780199219858.001.0001}{DOI}.

\end{thebibliography}
\end{document}